\documentclass[preprint,12pt]{elsarticle}

\usepackage{graphicx}
\graphicspath{{figure/}}
\usepackage{seqsplit}
\usepackage{amsmath}
\usepackage{algorithm}
\usepackage{algpseudocode}
\usepackage{float}
\usepackage{hyperref}
\usepackage{caption}
\usepackage{booktabs}
\usepackage{url}
\usepackage{subcaption}
\usepackage{xcolor}
\usepackage{multirow}
\usepackage{tikz}
\usetikzlibrary{shapes.geometric, arrows.meta, positioning}

\journal{Elsevier}

\begin{document}

\begin{frontmatter}



\title{Efficient Panelization of Non-convex PCB Modules Based on a Nested Bi-level Optimization Method} 

\author[label1]{YuHang Liu} \author[label1,label2]{Ning Xu} \author[label3]{Yu Chen} 
\affiliation[label1]{organization={School of Materials and Microelectronics},
             addressline={Wuhan University of Technology},
             city={Wuhan},
             postcode={430070},
             state={Hubei},
             country={China}}
\affiliation[label2]{organization={School of Information Engineering},
             addressline={Wuhan University of Technology},
             city={Wuhan},
             postcode={430070},
             state={Hubei},
             country={China}}
\affiliation[label3]{organization={School of Mathematics and Statistics},
             addressline={Wuhan University of Technology},
             city={Wuhan},
             postcode={430070},
             state={Hubei},
             country={China}}
%

\begin{abstract}
The panelization of printed circuit board (PCB) is a variant of the classical two-dimensional irregular packing problem, where multiple PCBs are to be arranged in a \emph{PANEL} to maximize the space utilization rate. To address this challenge efficiently, this paper proposes a heuristic-assisted differential evolution algorithm with double level constraint iterated local search (DE-DCILS), where a nested bi-level optimization scheme is deployed to optimizing both the orientations and the panelization mode of PCB modules, and a heuristic search process is further deployed to improve the space utilization rate. It is validated that the DE-DCILS outperforms the compared algorithms on the selected benchmark problems deriving from industrial cases, and numerical results also demonstrate that it can accommodate various \emph{PANEL} settings to get the optimized panelizaiton results within a short runtime. The experimental results demonstrate that DE-DCILS exhibits superior performance in various scenarios of PCB panelization, thereby meeting the primary requirement of automated PCB panelization optimization in industry.
\end{abstract}




\end{frontmatter}



\section{Introduction}
Printed circuit board (PCB) panelization aims to arrange multiple boards onto a shared manufacturing \emph{PANEL} to streamline fabrication, assembly, and depanelization. The objective is to maximize the utilization of the panel space subject to a minimum separation constraint, which directly affects production throughput, material usage, and the overall cost of manufacturing. Recent industrial studies emphasize that improper panelization can increase handling effort, increase defect risks, and restrict downstream assembly operations, underscoring its importance in modern electronics manufacturing~\cite{lyczek2024review,spitz2024design}, while panel-based production can reduce material and processing expenses by standardizing the \emph{PANEL} size and minimizing waste~\cite{brakora2020project}.

The inputs of a PCB panelization algorithm include the geometric information of PCB modules, the length and width of the \emph{PANEL}, as well as the minimum separation requirement between adjacent PCB modules, and the objective is to generate feasible layouts satisfying industrial manufacturing constraints with high space utilization. Thus, it can be formulated as a variant of the two-dimensional irregular packing problem (2D-IPP), in which multiple irregular board shapes are placed without overlap in a bounded region. With the increasing complexity of PCBs, panelization design faces mounting challenges in balancing space efficiency, manufacturability, and production robustness, making simple rule-based strategies difficult to scale while maintaining solution quality.

Although panelization plays a very important role in the PCB manufacturing process, only a limited number of studies on panelization algorithms have been published. Agrawal~\cite{agrawal1993minimising} examined panel cutting from a classical optimization perspective.  By formulating rectangular sheet trimming under orthogonal guillotine cuts and enumerating first- to fifth-order cutting patterns, optimal layouts were obtained through a branch-and-bound search, with most benchmark cases achieving over eighty percent optimality within second- or third-order patterns.
Tester~\cite{tester1999reduction} investigated PCB panelization for component placement and proposed methods to improve throughput and operational efficiency by optimizing panel layouts, PCB rotation angles, placement sequences, and feeder allocation using a genetic algorithm. Wang and Potter~\cite{wang2005pcbpanel} provided a practical panelization engine that simulates the arrangement of PCBs under user-defined constraints, including \emph{PANEL} dimensions, matrix limits, uniform board sizes, and optional rotation, and outputs the configuration with maximum material utilization. Ou \emph{et al.}~\cite{ou2024automatic} modeled the imposition task as a sequential decision process and trained an agent to generate adaptive panel layouts, developing a reinforcement learning method that allows the system to learn placement strategies directly from interaction rather than relying on fixed heuristics. Existing panelization algorithms cannot strike a balance between computational complexity and performance and are unable to efficiently tackle complicated industrial cases.

In addition to the panelization problem, a variety of 2D-IPP variants have been investigated. Given the NP-hard nature of packing and nesting problems, tailored heuristic approaches have been developed to address them with relatively low computational overhead. Lai and Chan~\cite{lai1997developing} constructed maximum usable spaces through orthogonal cuts and employed simulated annealing to explore feasible placements, demonstrating the effectiveness of maximal-space strategies in reducing material waste in the cutting stock problem. Parre{\~n}o \emph{et al.}~\cite{parreno2010hybrid} developed a maximal-space heuristic for the container loading problem and proposed a new GRASP algorithm for solving three-dimensional bin packing problems. Moreover, Zhu and Lim~\cite{zhu2012new} proposed a heuristic for evaluating the fitness of residual spaces and used a tree search to decide the best residual space-block pair at each step.
Wang \emph{et al.}~\cite{wang2025goal} introduced a local search mechanism guided by maximal residual space for circle-container packing, developing a goal-driven iterated local search for solving the circle bin-packing problem with rectangular items.

The custom-designed heuristic methods address the target problems efficiently, whereas their performance is sensitive to the quality of the initial layout and the characteristics of the problems to be solved. Accordingly, population-based metaheuristics have been introduced to develop more generalizable algorithms. Fang \emph{et al.}~\cite{fang2012solving} employed an adaptive mutation strategy to improve the search efficiency of a discrete differential evolution (DE) algorithm equipped with a tailored encoding method. Gomez and Terashima-Mar{\'\i}n~\cite{gomez2018evolutionary} embedded differential evolution within a bi-objective hyper-heuristic framework for two-dimensional bin packing, addressing both utilization and balance under varying bin dimensions and nonlinear evaluation criteria.
To address the non-guillotine cutting problem efficiently, Gon{\c{c}}alves and W{\"a}scher~\cite{gonccalves2020mip} developed a hybrid algorithm combining a placement procedure with a biased random-key genetic algorithm for solving a mixed-integer programming model. Xu \emph{et al.}~\cite{xu2026improved} combined differential evolution with vector no-fit polygon (NFP) and mixed-integer programming to obtain high-quality layouts for irregular contours, improving solution quality for complex geometric arrangements.

{\color{blue}Recent studies have further explored evolutionary and hybrid metaheuristic approaches for closely related two-dimensional irregular packing and nesting problems. Meng \emph{et al.}~\cite{meng2025enhancing} combined a modified genetic algorithm with image-processing techniques for two-dimensional irregular pattern packing. Lou \emph{et al.}~\cite{lou2025efficient} integrated an enhanced no-fit polygon method with an improved simplified atavistic differential evolution algorithm and adaptive container resizing for irregular texture nesting. Luo \emph{et al.}~\cite{luo2026permutation} proposed a permutation-coded evolutionary algorithm with a heuristic decoding strategy for the two-dimensional irregular bin packing problem in industrial manufacturing. Liu \emph{et al.}~\cite{liu2026modular} developed a modular adaptive hybrid metaheuristic based on distributed population evolution for 2D irregular packing with non-convex geometric constraints. These recent studies indicate a growing trend toward combining population-based global search with problem-specific geometric handling or local optimization mechanisms for complex irregular packing problems. However, directly applying evolutionary search to PCB panelization remains challenging because the complex and highly irregular geometries of PCB modules, together with strict non-overlap and separation constraints, make it difficult for population-based global search alone to efficiently generate high-quality feasible layouts.}

Existing studies suggest that for various variants of the 2D-IPP, it is promising to develop efficient algorithms by integrating global search capabilities with problem-specific local refinement mechanisms. These algorithms adopt heuristic strategies to generate nesting layouts satisfying spacing constraints, and generating such layouts can be time-consuming for industrial PCB cases with complex non-convex outlines. In this research, we propose a heuristic-assisted differential evolution algorithm with double-level constraint iterated local search (DE-DCILS), an industry-oriented PCB panelization algorithm for arranging multiple PCB modules within a raw \emph{PANEL}. The main contributions of this work are summarized as follows.
\begin{itemize}
\item An industry-oriented framework is formulated by addressing a general optimization model of PCB panelization.  The formulation considers practical fabrication requirements of panelized PCB, including complex non-convex PCB Profiles, \emph{PANEL} boundary constraints, minimum separation constraints, and layout utilization.
\item A nested optimization pattern is proposed to solve the PCB panelization problem. The differential evolution (DE) is employed to explore candidate orientation combinations, and the double-level constraint iterated local search (DCILS) is used to refine module placement under geometric and separation constraints.
\item A utilization heuristics based on dynamic maximal space (UH\_DMS)  is developed to support practical layout construction. It efficiently generates feasible \emph{PANEL} layouts by incorporating rotation handling, adaptive separation control, conflict avoidance, and dynamic maximal-space management.
\item A comprehensive benchmark suite derived from industrial PCB panelization cases is established to evaluate the proposed method. The benchmark instances include PCB modules with complex boundary profiles, different \emph{PANEL} settings, and varying distance constraints.
\end{itemize}

Rest of this paper is structured as folows. Section~\ref{sec:preliminary} presents the optimization model of the PCB panelization problem, and Section~\ref{sec:methods} details the proposed DE-DCILS algorithm. In Section~\ref{sec:computational experiments}, the proposed DE-DCILS are evaluated in diverse scenarios to validate its generalization and robustness. Finally, Section~\ref{sec:conclusion} concludes the paper and outlines directions for future research.

\section{The optimization model of PCB panelization}
\label{sec:preliminary}
\begin{figure}[htbp] \centering \begin{minipage}[c]{0.20\linewidth} \centering \includegraphics[width=\linewidth]{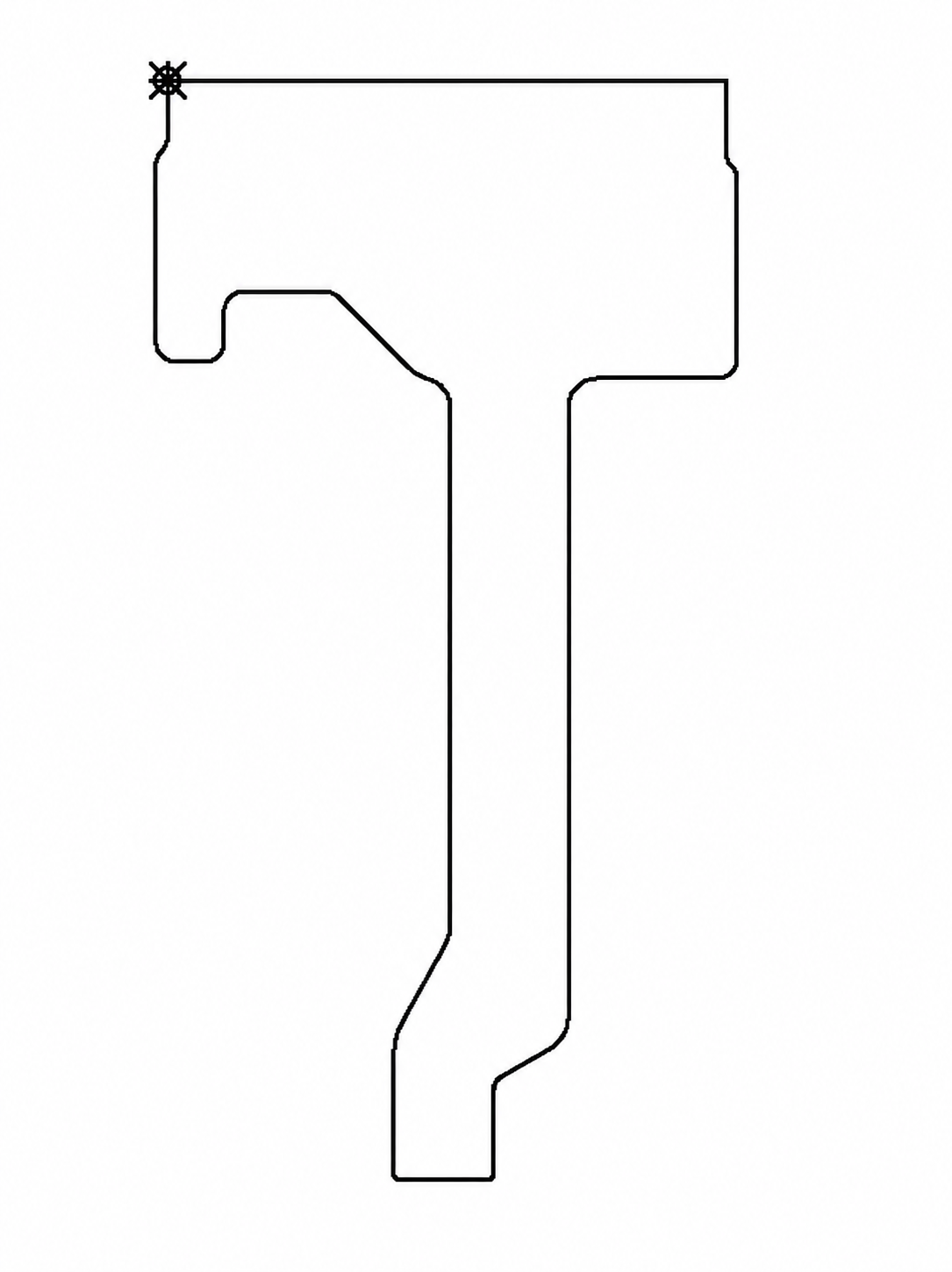} \\[-1mm] \textbf{PCS} \end{minipage} \hfill \begin{minipage}[c]{0.06\linewidth} \centering \Large\(\Rightarrow\) \end{minipage} \hfill \begin{minipage}[c]{0.32\linewidth} \centering \includegraphics[width=\linewidth]{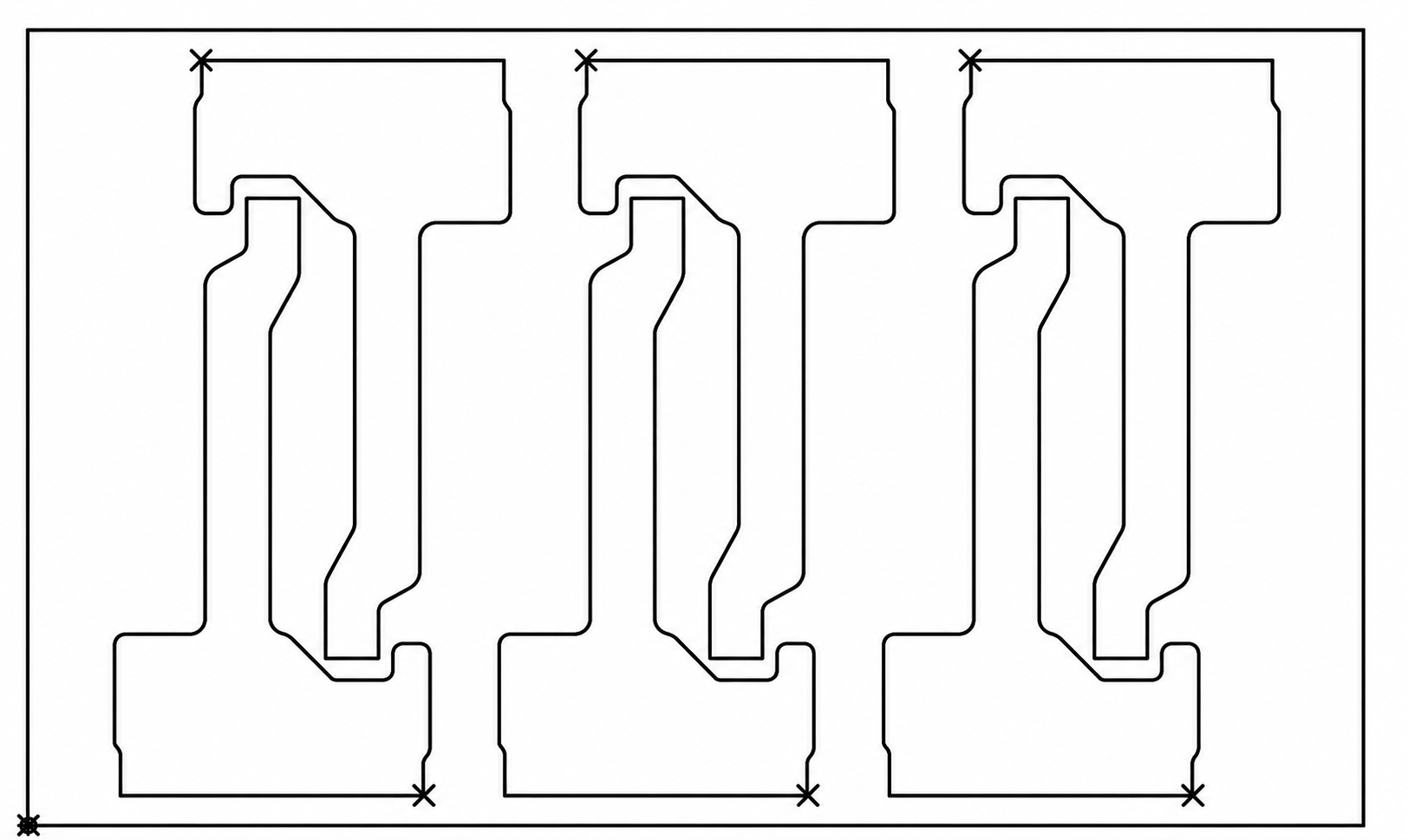} \\[-1mm] \textbf{SET} \end{minipage} \hfill \begin{minipage}[c]{0.06\linewidth} \centering \Large\(\Rightarrow\) \end{minipage} \hfill \begin{minipage}[c]{0.26\linewidth} \centering \includegraphics[width=\linewidth]{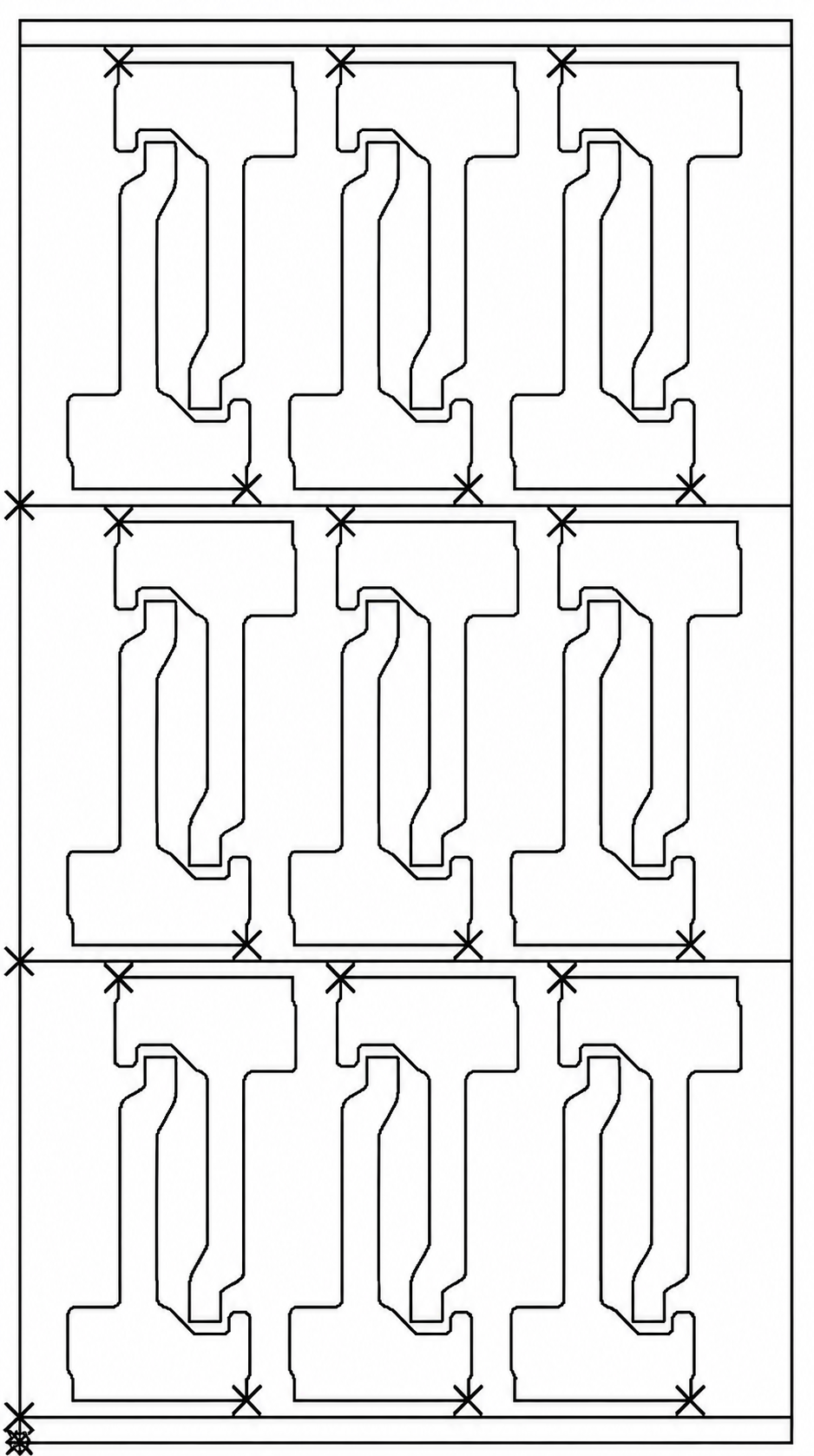} \\[-1mm] \textbf{PANEL} \end{minipage} \caption{The fabrication-friendly nesting pattern for PCB Panelization.} \label{fig:panelization} \end{figure}

In this research, we formulate the PCB panelization problem as a mixed-variable constrained optimization problem. Let $\mathcal{P}$ denote the geometric region of the \emph{PANEL}
\[ \mathcal{P} = \{ (x,y) \mid 0 \le x \le W_{\mathcal{P}},\; 0 \le y \le H_{\mathcal{P}}\}
\label{eq:panel_set},\] $\mathcal{I} = \{1,\dots,n\}$ the set of PCB pieces (PCS), and $\mathcal{B}_i = \mathcal{E}_i \cup \mathcal{A}_i$ the set of geometric outline of the PCS $i$, which consists of line segments $\mathcal{E}_i$ and circular arcs $\mathcal{A}_i$. The placement of each PCS $i$ is determined by the position of its datum point $(x_i,y_i)$ and the orientation angle $\theta_i \in \Theta$, and any outline point $q=(x,y)^T\in\mathcal{B}_i$ is placed in \emph{PANEL} coordinate system as
\begin{equation}\label{eq:rigid_transform}
T_i(q) =
\begin{pmatrix} x_i \\ y_i \end{pmatrix} +
\begin{pmatrix} \cos\theta_i & -\sin\theta_i \\ \sin\theta_i & \cos\theta_i \end{pmatrix} q.
\end{equation}
The goal of panelization is to maximize the utilization of the \emph{PANEL} area subject to geometric and separation constraints
\begin{align}
& \max \; U = \frac{S_{_{PCS}}}{S_{\mathcal{P}}}
\label{eq:objective}\\
&\text{subject to}\nonumber\\
& T_i(q_i) \in \mathcal{P}, \quad \forall q_i \in \mathcal{B}_i,
\label{eq:panel_bounds}\\
&\text{dist}(T_i(q_i), T_j(q_j)) \ge s, \quad
 \forall i \ne j, \;\forall\, q_i \in \mathcal{B}_i, \; \forall\, q_j \in \mathcal{B}_j,
 \label{eq:edge_edge}\\
&i,\,j\,\in\mathcal{I}=\{1,\dots,n\},\nonumber
\end{align}
where the total area of all nested PCS is denoted by $S_{{_{PCS}}}$ and the total \emph{PANEL} area by $S_{\mathcal{P}}$.
Constraint~\eqref{eq:panel_bounds} ensures that all PCS are placed within the \emph{PANEL} region, and the minimum clearance requirement between different PCS is enforced by \eqref{eq:edge_edge}, where $s$ is a positive threshold determined by the fabrication requirement. As illustrated in Fig.~\ref{fig:panelization}, the panelization layout
facilitating the fabrication of nested PCS typically consists of multiple sets, where a set is composed of several PCS arranged together.

\section{Methods}
\label{sec:methods}

To efficiently address the optimization model described by \eqref{eq:objective},\eqref{eq:panel_bounds},\eqref{eq:edge_edge}, we propose a heuristic-assisted differential evolution and double level constraint iterated local search (DE-DCILS) algorithm presented in Algorithm~\ref{alg:pcb_optim}. It starts by parsing PCS to generate the geometric information \emph{Profile} including edges and arcs and datum points. 
Next, it initializes the best panelization solution $sol^*$ and the associated utilization value $bestutil$ (Lines~\ref{alg:line:1}--\ref{alg:line:2}), and iterates for $max\_iter$ times to obtain the optimized panelization result (Lines~\ref{alg:line:3}--\ref{alg:line:14}).

For each iteration, the angle set $\Theta_{\mathrm{cand}}$ is generated using the DE-based orientation search ($DE\_OS$) strategy (Line~\ref{alg:line:4}). Then, the procedure of generating of module combination ($GenerateMC$) is first executed to generate the multi-PCS combination for given $\theta\in\Theta_{\mathrm{cand}}$ (Line~\ref{alg:line:6}). The utilization heuristics based on dynamic maximal space (UH\_DMS) is then applied to further optimize the module arrangement and generate $layout$, which denotes the final panelization result used for utilization evaluation (Line~\ref{alg:line:7}). The utilization of $layout$ is calculated as $currutil$ (Line~\ref{alg:line:8}). If $currutil$ outperforms the current best utilization $bestutil$, the optimal solution $sol^*$ and the best utilization value $bestutil$ are updated (Lines~\ref{alg:line:9}--\ref{alg:line:12}). After all iterations are completed, the algorithm returns the optimal PCB panelization solution $sol^*$ (Line~\ref{alg:line:15}).

\begin{algorithm}[htp]
\caption{DE-DCILS}\label{alg:DE-DCILS}
\label{alg:pcb_optim}
\begin{algorithmic}[1]
\State Parse PCS to generate $\emph{Profile}$;\label{alg:line:1}
\State Initialize $sol^*$, $best\_util$;\label{alg:line:2}
\For{$iter = 1$ to $max\_iter$}\label{alg:line:3}
    \State $\Theta_{\mathrm{cand}} = DE\_OS(\emph{Profile})$;\label{alg:line:4}

    \For{each $\theta \in \Theta_{\mathrm{cand}}$}
        \State $M_k = GenerateMC( \emph{Profile},\theta,s,k)$;\label{alg:line:6}
        \State $layout = UH\_DMS(M_k,s,P)$;\label{alg:line:7}
        \State $currutil = \text{CalculateUtil}(layout)$;\label{alg:line:8}
        \If{$currutil > bestutil$}\label{alg:line:9}
            \State $sol^* = layout$;
            \State $bestutil = currutil$;
        \EndIf\label{alg:line:12}
    \EndFor

\EndFor\label{alg:line:14}
\State \Return $sol^*$\label{alg:line:15}
\end{algorithmic}
\end{algorithm}

\subsection{Differential Evolution for Orientation Exploration}

\begin{algorithm}[htp]
\caption{$DE\_OS(\emph{Profile})$}
\label{alg:de_angle_explorer}
\textbf{Input:} PCS data \emph{Profile}\\ 
\textbf{Output:} \(\Theta_{\mathrm{cand}}\)
\begin{algorithmic}[1]
    \State Set \(E = \emptyset\), \(g = 0\), \(stall = 0\), and \(F_s = 0.6\);
    \State Initialize \(X=\{\theta_j\}_{j=1}^{N}\) by \eqref{eqn:ind}, \(U_{\mathrm{prev}}\) by \eqref{eqn:Uprev};

    \While{\(g < G_{\max}\) \textbf{and} \(stall < 2\)}
        \For{each candidate angle \(\theta_j \in X\)}
            \State Perform mutation by \eqref{eqn:mut};
            \State Compute \(CR_j\) by \eqref{eq:cr_adaptive};
            \State Perform crossover to generate \(u_j\) by \eqref{eqn:xor1};
            \State Perform selection  based on \eqref{eq:rough_utilization};
            \State Update \(F_s = F_j\) if \(u_j=y_j\) and \(u_j\) is retained;
        \EndFor

        \State Obtain the best angle \(\theta_{\mathrm{best}}\) in \(X\) by \eqref{eq:rough_utilization};
        \State Set \(U_{\mathrm{best}} = U_{}(\theta_{\mathrm{best}})\) and add \(\theta_{\mathrm{best}}\) to \(E\);

        \If{\(U_{\mathrm{best}}-U_{\mathrm{prev}}<\varepsilon\)}
            \State \(stall = stall+1\);
        \Else
            \State \(stall = 0\);
            \State \(U_{\mathrm{prev}} = U_{\mathrm{best}}\);
        \EndIf

        \State \(g = g+1\);
    \EndWhile
    \State \(\theta^*=\arg\max_{\theta\in E}U(\theta)\);\label{alg:line:21}
    \State Generate refined angle set \(\Theta_{\mathrm{ref}}\) by \eqref{eq:theta_ref};
    \State Let $\Theta_{cand}$ be the set of the best $N_{\mathrm{cand}}$ members of \(\Theta_{\mathrm{ref}}\).\label{alg:line:23}
    \State \Return \(\Theta_{\mathrm{cand}}\);

\end{algorithmic}
\end{algorithm}

Due to the NP-hardness of the panelization problem, we propose a DE-based orientation search (DE\_OS) to obtain promising orientation settings for full utilization of raw panels. It is called at Line \ref{alg:line:4} of Algorithm \ref{alg:DE-DCILS}, and the procedure is presented in Algorithm \ref{alg:de_angle_explorer}.


\subsubsection{Population initialization}
The DE population is randomly initialized as
\begin{equation}
\label{eqn:ind}
X=\left\{\theta_j \mid \theta_j \in [0,\pi],\; j=1,\ldots,N\right\}.
\end{equation}

\subsubsection{Mutation}
For each candidate angle $\theta_j \in X$, a mutant angle is generated using the \emph{DE/rand/1} mutation strategy~\cite{storn1997differential}:
\begin{equation}
\label{eqn:mut}
y_j=\theta_{r_1}+F_j\left(\theta_{r_2}-\theta_{r_3}\right),
\end{equation}
where $y_j$ denotes the mutant angle generated for the $j$-th candidate angle $\theta_j$. The indices $r_1$, $r_2$, and $r_3$ are mutually distinct and are randomly selected from ${1,\ldots,N}$.
{\color{red}The scale factor $F_j$ controls the magnitude of the angular perturbation. Inspired by the success-based parameter adaptation mechanism in adaptive DE~\cite{zhang2009jade}, $F_j$ is generated around the scale factor associated with the most recently successful mutation using a Cauchy perturbation:
\begin{equation}
\label{eqn:scale_factor}
F_j=\max\left\{0.4,\;\min\left\{0.8,\;F_s+0.1\cdot\operatorname{Cauchy}(0,1)\right\}\right\},
\end{equation}
where $F_s$ denotes the scale factor associated with the most recently successful mutation, and $\operatorname{Cauchy}(0,1)$ denotes a standard Cauchy random variable. The stochastic perturbation allows the scale factor to vary around a previously successful value, while restricting $F_j$ to $[0.4,0.8]$ prevents excessively small or large angular perturbations. Before any successful mutation is available, $F_s$ is initialized to 0.6, which is the midpoint of the predefined interval $[0.4,0.8]$ and provides a neutral initial setting without bias toward a smaller or larger perturbation magnitude. A mutation is regarded successful when its corresponding trial angle is retained by the selection operation. In this case, $F_s$ is updated to the corresponding $F_j$; otherwise, $F_s$ remains unchanged.}

\subsubsection{Crossover}

For the $j$-th candidate angle $\theta_j$, the trial angle $u_j$ is defined as
\begin{equation}
\label{eqn:xor1}
u_j=\begin{cases}y_j, & \text{if } \operatorname{rand}() \leq CR_j,\\[2mm]\theta_j, & \text{otherwise.}
\end{cases}
\end{equation}

{\color{red}To balance the preservation of promising angles and the exploration of non-optimal angles, the crossover rate is assigned according to the estimated utilization of each candidate angle. This quality-dependent crossover design is consistent with the fitness-based crossover principle in adaptive DE, where better individuals are assigned smaller crossover rates to retain more high-quality information~\cite{cheng2024fitness}. The crossover rate is defined as
\begin{equation}
\label{eq:cr_adaptive}
CR_j=
\begin{cases}
0.4, & \text{if } U_{}(\theta_j)\geq U_{\mathrm{prev}},\\[2mm]0.8, & \text{otherwise.}
\end{cases}
\end{equation}
where $U(\theta_j)$ denotes the estimated utilization corresponding to the orientation angle $\theta_j$, and $U_{\mathrm{prev}}$ denotes the highest estimated utilization in the population before the current update. Since $U_{\mathrm{prev}}$ represents the best current estimated utilization, candidate angles that achieve this value are assigned $CR_j=0.4$, giving a higher probability of retaining their current orientations. In contrast, the remaining candidate angles are assigned $CR_j=0.8$, increasing the probability of inheriting the mutant angle and thereby encouraging angular exploration. The values 0.4 and 0.8 are used as two distinct non-extreme crossover levels: the lower value preserves promising orientations while still allowing mutation, whereas the higher value promotes exploration without completely discarding the current orientation. Thus, the two values provide distinct crossover intensities for promising and non-optimal candidate angles while avoiding the extreme crossover probabilities of 0 and 1.}

The evaluation of each candidate angle is based on a utilization estimation procedure to reduce the computational cost. Let $A_i$ denote the actual area of the $i$-th PCS, and let $W_i(\theta_j)$ and $H_i(\theta_j)$ denote the width and height of its axis-aligned bounding box after applying the common rotation angle $\theta_j$. The  utilization is estimated by
\begin{equation}
\label{eq:rough_utilization}
U_{}(\theta_j)=
\frac{\sum_{i=1}^{n} A_i}
{\sum_{i=1}^{n} W_i(\theta_j)H_i(\theta_j)},
\end{equation}
where $n$ is the number of PCS instances.
The highest rough utilization in the population is denoted by
\begin{equation}
\label{eqn:Uprev}
U_{\mathrm{prev}}=\max_{\theta_j\in X}
U(\theta_j).
\end{equation}

\subsubsection{Selection}
For each candidate angle $\theta_j$, the crossover trial angle $u_j$ is compared to $\theta_j$ according to their estimated utilization rates, and the angle with the highest estimated utilization is retained in the population. After updating all candidate angles, the best angle in the current population is added to the retained orientation set $E$. If $U_{\mathrm{best}}-U_{\mathrm{prev}}<\varepsilon$, the current iteration is considered stagnant; otherwise, the stagnation counter is reset. Meanwhile, the best-so-far utilization $U_{\mathrm{prev}}$ is updated to $U_{\mathrm{best}}$.

An orientation set for further refinement is generated from the archived promising angle set $E$. As shown in Lines~\ref{alg:line:21}--\ref{alg:line:23} of Algorithm~\ref{alg:de_angle_explorer}, the best member $\theta^*$ of $E$ is selected first, and the orientation set for further refinement is then constructed as
\begin{equation}
\label{eq:theta_ref}
\Theta_{\mathrm{ref}}=E\bigcup\left\{
\theta^* +m\Delta\theta_{\mathrm{ref}}
\mid
m=-q,\ldots,q\right\}.
\end{equation}
Finally, the best $N_{\mathrm{cand}}$ members of $\Theta_{\mathrm{ref}}$ are selected to form $\Theta_{\mathrm{cand}}$ for subsequent generation and refinement of nested-layouts.

\subsection{Generation of the k-th Order Group of PCS}

As presented in Algorithm \ref{alg:generate_multimodules}, the procedure for generating a $k$-th order PCS combination, denoted by \emph{GenerateMC}, works in a nested pattern.
Given the input geometric data \emph{Profile} and orientation angle $\theta$, the PCS geometry is first rotated to obtain $R$ (Line~\ref{line:alg2_rotate}). Overlap elimination is then applied to the combination of $R$ and \emph{Profile} to remove infeasible intersections and generate a feasible layout $F$ (Line~\ref{line:alg2_overlap}). Then, the double-level constraint iterated local search (DCILS) is employed to further refine the placement subject to the separation constraint $s$, producing the optimized base module $M_1$ (Line~\ref{line:alg2_dcils}). The nested iteration process presented in Lines~\ref{line:alg2_expand_strat}--\ref{line:alg2_expand_end} is repeated $k-1$ times to generate a $k$-th order combination of PCS.

\begin{algorithm}[!ht]
\caption{$GenerateMC( \emph{Profile},\theta,s,k)$}
\label{alg:generate_multimodules}
\textbf{Input:} geometry data \emph{Profile}, orientation angle $\theta$, separation $s$, module scale $k$\\
\textbf{Output:} $k$-th order PCS combination $M_k$
\begin{algorithmic}[1]
    \State Rotate the \emph{Profile} for $\theta$ to generate $R$;\label{line:alg2_rotate}
    \State $F = OverlapElimination(R\cup\emph{Profile})$\label{line:alg2_overlap};
    \State $M_1 = {DCILS}(F,s)$\label{line:alg2_dcils};

    \For{$i=2$ to $k$}\label{line:alg2_expand_strat}
        \State $C = M_{i-1} \cup M_1$;\label{line:alg2_combine}
        \State $F = OverlapElimination(C)$;\label{line:alg2_iter_oe}
        \State $M_i = {DCILS}(F,s)$;\label{line:alg2_iter_dcils}
    \EndFor\label{line:alg2_expand_end}

    \State \Return $M_k$
\end{algorithmic}
\end{algorithm}

\subsubsection{The overlap elimination of PCS group}
An efficient strategy of overlap elimination ($ OverlapElimination()$) is proposed to remove inter-PCS overlaps while maintaining layout compactness. Since the procedure is designed to eliminate overlap between two PCS instances (or PCS combinations), one is kept fixed while the other, referred to as the target PCS, is moved along the coordinate axes until the overlap is eliminated.
PCB panelization requires a minimum separation distance between PCS instances. Therefore, only candidate positions satisfying the spatial feasibility constraints are considered feasible. A feasible candidate position is evaluated by a composite score:
{\color{blue}
\begin{equation}
\label{eq:fs}
f_{\text{s}}
= w_a\,S_{\text{area}}
+ w_e\,S_{\text{edge}}
+ w_f\,S_{\text{fit}} .
\end{equation}}
where
\begin{align*}
S_{\text{area}}
= \frac{A_{\text{sum}}}{A_{\text{bbox}}}, 
S_{\text{edge}}
= 1 - \frac{d_{\text{edge}}}{L_{\max}}, 
S_{\text{fit}}
= 1 - \lvert r_{\text{mod}} - r_{\text{panel}} \rvert .
\end{align*}
Here, $A_{\text{bbox}}$ denotes the area of the minimum bounding region covering the PCS combination, and $A_{\text{sum}}$ denotes the total area of the PCS in the combination. The term $d_{\text{edge}}$ denotes the minimum distance from the candidate PCS to the \emph{PANEL} boundary, and $L_{\max}$ is the maximum internal distance within the \emph{PANEL}. The aspect ratios of the PCS combination and the \emph{PANEL} are denoted by $r_{\text{mod}}$ and $r_{\text{panel}}$. The metric $S_{\text{area}}$ measures the ratio of the total PCS area to the bounding-region area, $S_{\text{edge}}$ evaluates the proximity of the candidate PCS to the \emph{PANEL} boundary, and $S_{\text{fit}}$ measures the aspect-ratio compatibility between the PCS combination and the \emph{PANEL}. Accordingly, the $GenerateMC$ function returns a $k$-th order combination with the best evaluation result of \eqref{eq:fs}. {\color{blue}By default, the inertia weights are set as $(w_a,w_e,w_f)=(0.5,0.3,0.2)$\footnote{It is confirmed by elementary parameter analysis performed in Section \ref{SenAna}.}.}

\subsubsection{DCILS-based refinement of PCS group}
Inspired by the adaptive disturbance strategy (ADS) \cite{benlic2013study} and the multi-type hierarchical perturbation mechanism (ILS-MP) \cite{qin2015iterated}, we propose a double-level constraint iterated local search (DCILS) for refinement of PCS group. Tailored to the two-dimensional spatial characteristics and industrial separation constraints of PCB panelization, DCILS follows an iterated local search framework based on tabu search~\cite{glover1989tabu} and is further enhanced by a cross-domain perturbation strategy. As presented by Algorithm~\ref{alg:dcils_ils_refinement}, DCILS first applies the tabu search (TS) to obtain an initial locally refined layout \(L^*\).
The output of TS is then perturbed by the cross-domain perturbation (CDP) operator with a perturbation step size of \(\lambda h\) to start the subsequent round of TS. This iterative procedure is repeated for $T_{max}$ times, and the best-so-far result is returned as $L^*$. The size of the step \(h\) is gradually reduced by the decay factor \(\alpha\) with a lower bound \(h_{\min}\), allowing coarse exploration in the initial iterations and finer local adjustment in the subsequent iterations.

\begin{algorithm}[htp]
\caption{${DCILS}(F,s)$}
\label{alg:dcils_ils_refinement}
    \textbf{Input:} feasible PCS group $F$, separation $s$\\
    \textbf{Output:} refined PCS group $L^*$
\begin{algorithmic}[1]

    \State $h = h_0$, $t = 0$
    \State $L^* = \operatorname{TS}(F,s,h)$
    \State $f^* = f_s(L^*)$

    \While{$t<T_{\max}$}
        \State $\widetilde{L} = \operatorname{CDP}(L^*,s,\lambda h)$
        \State $L = \operatorname{TS}(\widetilde{L},s,h)$

        \If{$f(L)>f^*$}
            \State $L^* = L$
            \State $f^* = f_s(L)$
        \EndIf

        \State $h = \max(h_{\min},\alpha h)$
        \State $t = t+1$
    \EndWhile

    \State \Return $L^*$
\end{algorithmic}
\end{algorithm}

\begin{figure}[!htp]
\centering
\captionsetup[subfigure]{font=footnotesize}
\begin{minipage}[t]{0.32\linewidth}
    \centering
    \makebox[\linewidth][c]{\includegraphics[height=3.0cm, keepaspectratio]{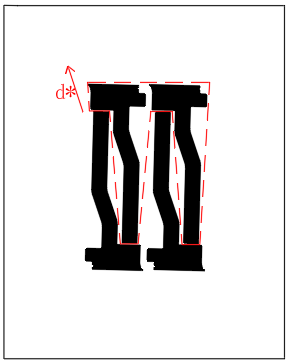}}
    \subcaption{A layout \(L\)}
    \label{fig:cdp_initial}
\end{minipage}
\hfill
\begin{minipage}[t]{0.32\linewidth}
    \centering
    \makebox[\linewidth][c]{\includegraphics[height=3.0cm, keepaspectratio]{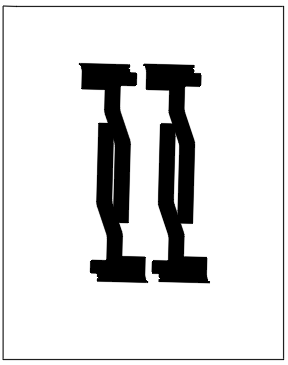}}
    \subcaption{The post-perturbation layout \(\hat{L}\) .}
    \label{fig:cdp_perturbed}
\end{minipage}
\hfill
\begin{minipage}[t]{0.32\linewidth}
    \centering
    \makebox[\linewidth][c]{\includegraphics[height=3.0cm, keepaspectratio]{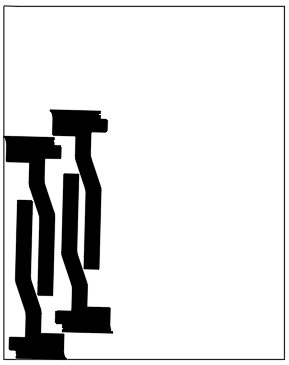}}
    \subcaption{The Legalized layout \(\tilde{L}\)}
    \label{fig:cdp_legalized}
\end{minipage}

\caption{The process of generating \(\tilde{L}\).  (a) By moving the selected PCS along the direction $d^*$ , (b) the disturbed layout $\widehat{L}$ is generated, and then (c) legalized to get the layout $\widetilde{L}$.}
\label{fig:cdp_process}
\end{figure}

\paragraph{Cross-Domain Perturbation}
The cross-domain perturbation procedure \emph{CDP} in Algorithm~\ref{alg:cross_domain_perturbation} is employed by the \emph{DCILS} framework to generate diverse starting layouts for subsequent tabu search. Given a layout \(L\), the separation constraint \(s\), and the step size \(\rho\), the procedure first selects a perturbed component set \(\mathcal{B}\) from \(L\). 
Then, a perturbation direction \(d^*\) is generated, and the selected component set \(\mathcal{B}\) is moved along \(d^*\) with step size \(\rho\) to generate a perturbed layout  \(\widetilde{L}\). If the perturbed layout violates the separation constraint, it is legalized using the $\operatorname{OverlapElimination}()$ procedure. The resulting feasible layout $\widetilde{L}$ is then returned to DCILS as the input to the subsequent tabu search. The CDP process is illustrated in
Fig.~\ref{fig:cdp_process}. The PCS set $\mathcal{B}$ in the dashed region is first selected from a layout \(L\)~(Fig.~\ref{fig:cdp_initial}); then the CDP is applied to move $\mathcal{B}$ along the direction $d^*$, generating the perturbed layout \(\widehat{L}\)~(Fig.~\ref{fig:cdp_perturbed}); Finally, the overlap elimination procedure is applied to obtain the legalized layout \(\widetilde{L}\)~(Fig.~\ref{fig:cdp_legalized}).

\begin{algorithm}[!ht]
\caption{$CDP(L,s,\rho)$}
\label{alg:cross_domain_perturbation}
\textbf{Input:} layout $L$, separation $s$, perturbation step size $\rho$.\\
\textbf{Output:} perturbed layout $\widetilde{L}$.
\begin{algorithmic}[1]
    \State Randomly select a component PCS set $\mathcal{B}$ from $L$;
    \State Randomly select a perturbation direction $d^*$;
    \State Generate $\widehat{L}$ by moving $\mathcal{B}$ along $d^*$ with step size $\rho$;
    \If{$\widehat{L}$ violates the separation constraint}
        \State $\widetilde{L} = {OverlapElimination}(\widehat{L})$;
    \EndIf

    \State \Return $\widetilde{L}$
\end{algorithmic}
\end{algorithm}

\paragraph{The tabu search with double neighborhoods}
As presented in Algorithm~\ref{alg:ts_double_neighborhood}, a tabu search with double neighborhoods is deployed to improve the layout of a PCS group. At each iteration, two  neighborhoods are generated from the current layout \(L\) using the step size \(h\). The first neighborhood \(\mathcal{N}_1\) is generated by moving an individual PCS by a small displacement determined by \(h\), which supports local refinement around the current layout. The second neighborhood \(\mathcal{N}_2\) is generated by applying coordinated displacements to a group of PCS instances or a local module region, which enables the algorithm to break out of iterative stagnation. The best candidate layout $L$ in $\mathcal{N}=\mathcal{N}_1\cup\mathcal{N}_2$ is then selected to update the current solution of TS. The counter $q$ records the number of consecutive stagnant iterations, and TS terminates once $q$ exceeds the preset threshold $Q_{\max}$. Finally, the explored best-so-far layout $L_b$ is returned as the output of the TS.

\begin{figure}[!t]
    \centering
    \begin{subfigure}{0.48\columnwidth}
        \centering
        \includegraphics[width=\linewidth]{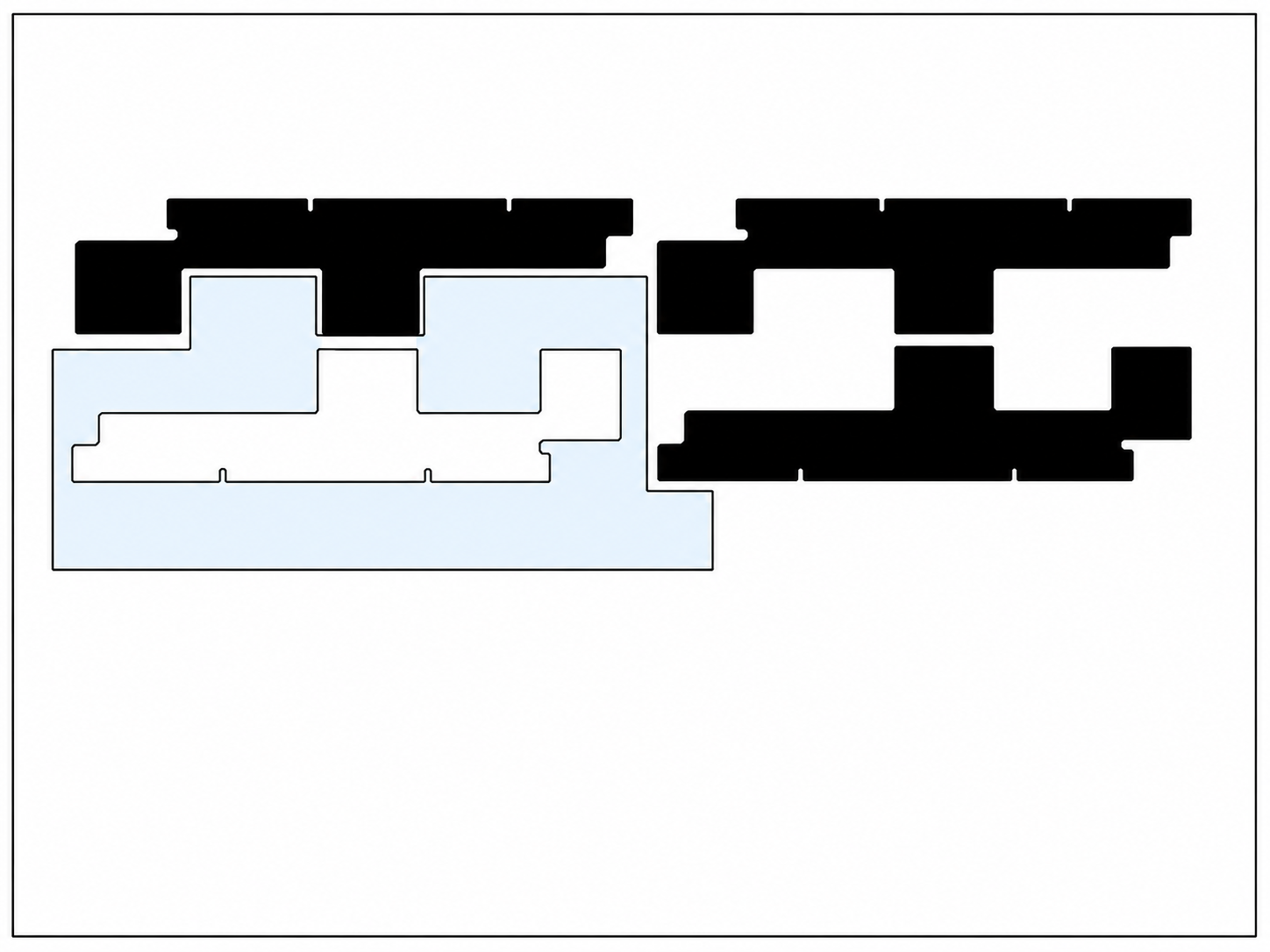}
        \caption{\(\mathcal{N}_{1}\)}
        \label{fig:ts_n1_1}
    \end{subfigure}
    \hfill
    \begin{subfigure}{0.48\columnwidth}
        \centering
        \includegraphics[width=\linewidth]{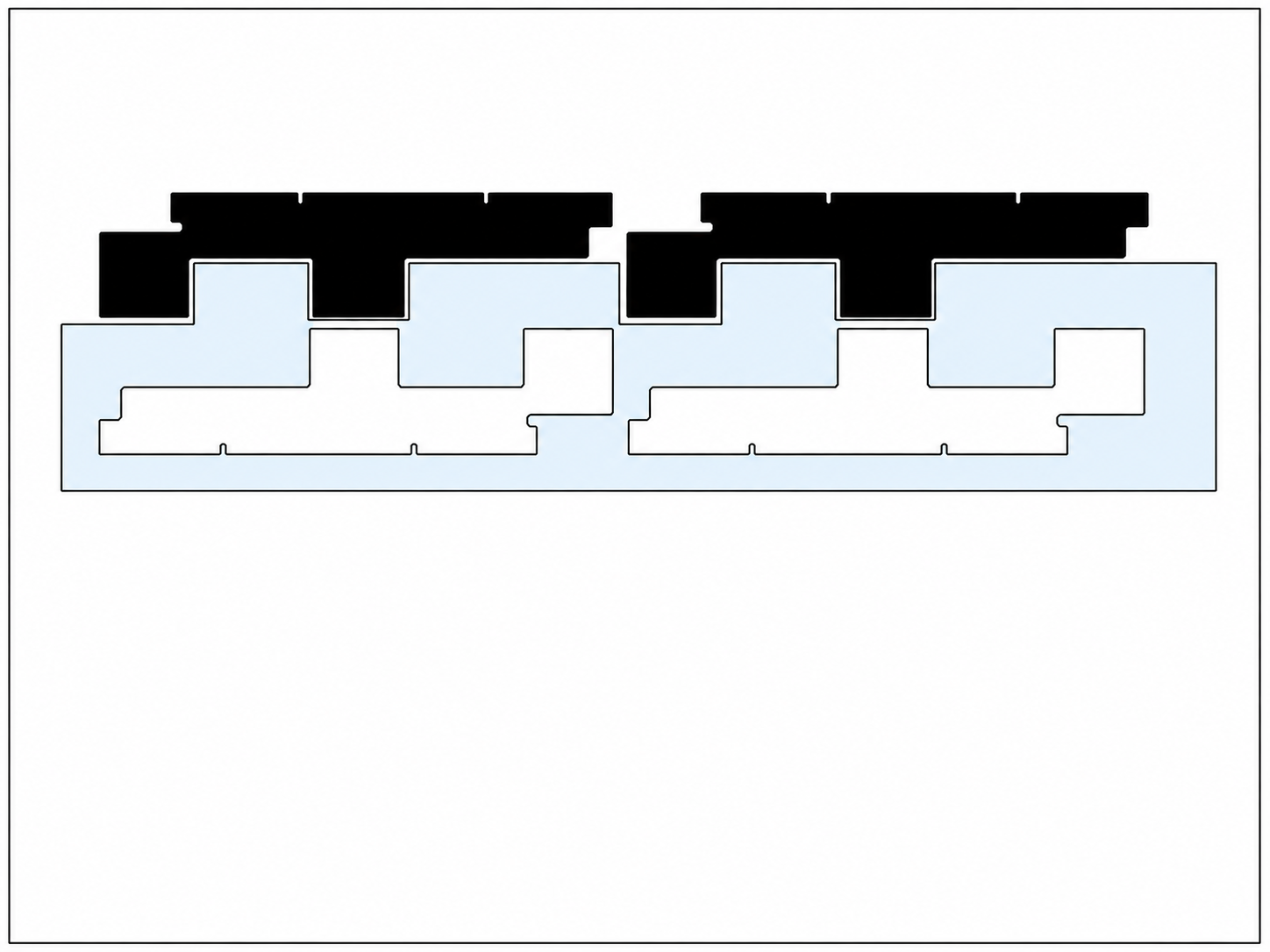}
        \caption{\(\mathcal{N}_{2}\)}
        \label{fig:ts_n2_1}
    \end{subfigure}
    \caption{The illustration of neighborhoods \(\mathcal{N}_1\) and \(\mathcal{N}_2\).}
    \label{fig:double_neighborhood}
\end{figure}

Figure~\ref{fig:double_neighborhood} further illustrates the construction of the two neighborhoods under different PCS arrangements. For each case, the displayed PCS arrangement represents the current layout $L$. The shaded region schematically indicates the feasible candidate search region around the selected PCS or PCS group, which is generated according to the movement step size \(h\) while satisfying the non-overlap constraint. In \(\mathcal{N}_1\), the shaded region is associated with the local movement of a selected individual PCS, whereas in \(\mathcal{N}_2\), it is associated with the coordinated movement of a selected PCS group or local module region. The two neighborhoods constitute the complete candidate neighborhood \(\mathcal{N}\).

\begin{algorithm}[!htp]
\caption{${TS}({L},s,h)$}
\label{alg:ts_double_neighborhood}
\textbf{Input:} layout $L$, separation $s$, step size $h$\\
\textbf{Output:} locally refined layout $L_b$
\begin{algorithmic}[1]

    \State Set $L_b = L$, $f_b = f(L_b)$, $q=0$;
    \State Initialize  the tabu list $\mathcal{T}$;

    \While{$q<Q_{\max}$}
        \State Generate two neighborhoods $\mathcal{N}_1$ and $\mathcal{N}_2$;
        \State Set $\mathcal{N} = \mathcal{N}_1 \cup \mathcal{N}_2$;



        \State Get the best untabued layout $L\in \mathcal{N}$;
        \If{$f(L)>f_b$}
            \State Let $L_b = L$, $f_b = f(L)$;
            \State $q = 0$;
        \Else
            \State $q = q+1$;
        \EndIf
        \State update the tabu list by $L$;
    \EndWhile

    \State \Return $L_b$
\end{algorithmic}
\end{algorithm}




\subsection{The Utilization Heuristic Based on Dynamic Maximal Space}
To construct the final \emph{PANEL} layout maximizing the space utilization, a utilization heuristic based on dynamic maximal space (UH\_DMS) is proposed to place the PCS combination $M_k$ into the \emph{PANEL} while satisfying the manufacturing constraints. The heuristic maintains a set of dynamic maximal spaces (DMSs) within the \emph{PANEL} and iteratively inserts available PCS or PCS groups into these spaces until no further feasible placement is possible.

\subsubsection{Definition of Dynamic Maximal Space}\label{1}
Drawing on the definition of ``maximal space''~\cite{lai1997developing}, this study defines a dynamic maximal space (DMS) as a connected unoccupied rectangular region that can accommodate at least one candidate PCS or PCS group derived from $M_k$. The DMS set is denoted as
\begin{equation}
DMSs = \{DMS_1,DMS_2,\ldots,DMS_n\},
\end{equation}
where each DMS is represented by
\begin{equation}
DMS_i = (x_{\min}^i, y_{\min}^i, x_{\max}^i, y_{\max}^i, A_i).
\end{equation}
Here, \((x_{\min}^i,y_{\min}^i)\) and \((x_{\max}^i,y_{\max}^i)\) denote the lower-left and upper-right coordinates of \(DMS_i\), and \(A_i\) denotes its area.



\subsubsection{DMS Management}\label{2}
To maximize \emph{PANEL} utilization defined in \eqref{eq:objective}, PCS or PCS groups are progressively inserted into the \emph{PANEL} layout based on a dynamic maximal-space management strategy.
%
%
When the \emph{PANEL} is initially empty, 
\begin{equation}
DMSs=\{\mathcal{P}\} = \{(0,0,W_{\mathcal{P}},H_{\mathcal{P}},W_{\mathcal{P}}\cdot H_{\mathcal{P}})\}.
\end{equation}
%
Once a PCS or PCS groups is placed into a selected DMS, the occupied region is removed from that space, and the remaining free region is updated through a split--merge--filter process. First, the residual region around the placed PCS or PCS group is decomposed into candidate rectangular sub-regions along the top, bottom, left, and right directions. Then, adjacent subspaces that are collinear and dimensionally aligned are merged to reduce unnecessary fragmentation. Finally, valid regions that can accommodate at least one remaining candidate PCS or PCS group under the minimum separation constraint \(s\) are added to \(DMSs\). 

\begin{figure}[!t]
    \centering

    \begin{subfigure}{0.42\columnwidth}
        \centering
        \includegraphics[width=\linewidth]{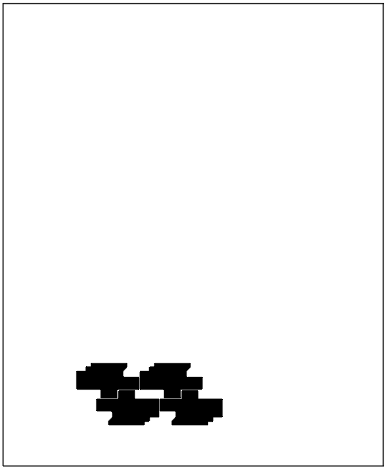}
        \caption{The selected DMS}
        \label{fig:smf_selected_dms}
    \end{subfigure}
    \hfill
    \begin{subfigure}{0.42\columnwidth}
        \centering
        \includegraphics[width=\linewidth]{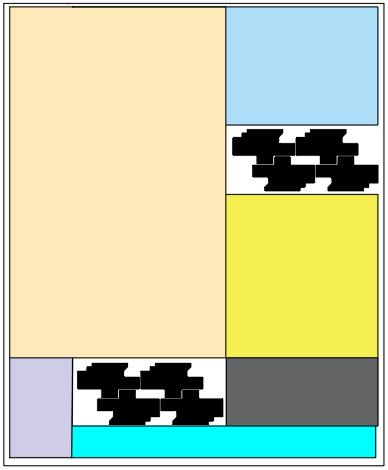}
        \caption{Split of the spare space}
        \label{fig:smf_split}
    \end{subfigure}

    \vspace{0.6em}

    \begin{subfigure}{0.42\columnwidth}
        \centering
        \includegraphics[width=\linewidth]{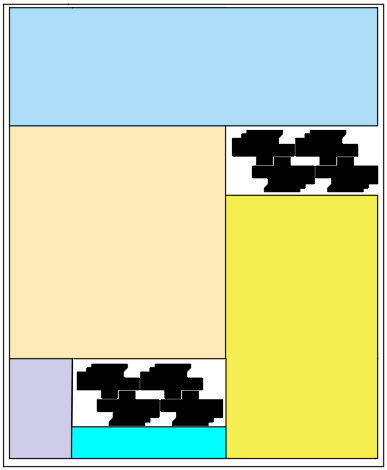}
        \caption{Merge of the rectangular subregions}
        \label{fig:smf_merge}
    \end{subfigure}
    \hfill
    \begin{subfigure}{0.42\columnwidth}
        \centering
        \includegraphics[width=\linewidth]{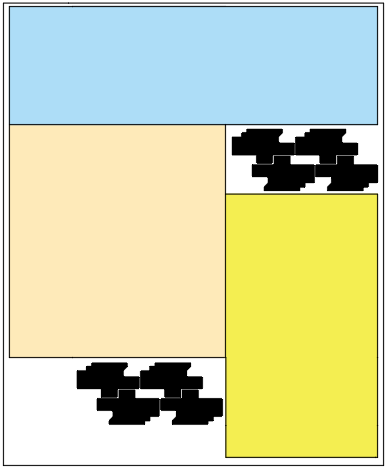}
        \caption{Filtering small subregions.}
        \label{fig:smf_filter}
    \end{subfigure}

    \caption{The process of split--merge--filter. (a) After inserting a PCS group into the selected DMS, (b) the unoccupied region is split into several rectangular sub-regions. (d) The adjacent and aligned sub-regions are merged, and the  sub-regions that cannot accommodate one PCS are filtered to get the updated DMSs.}
    \label{fig:split_merge_filter}
\end{figure}

The split--merge--filter process is illustrated in Fig.~\ref{fig:split_merge_filter}. After inserting a PCS or PCS group, the selected DMS (Fig. \ref{fig:smf_selected_dms} ) is split into several candidate rectangular subspaces (Fig. \ref{fig:smf_split}) . Then, adjacent and aligned subspaces are merged to form larger available regions (Fig. \ref{fig:smf_merge}), and  small or infeasible fragmented regions are filtered out to obtain the updated DMSs for subsequent PCS insertion (Fig. \ref{fig:smf_filter}).

\subsubsection{The Process of UH\_DMS}\label{3}
As presented in Algorithm \ref{alg:msu_panel_heuristic}, the input of this process is the PCS (group) $M_k$, the separation $s$ and the PANEL $\mathcal{P}$. $UH\_DMS$ first initializes a candidate PCS set \(\mathcal{C}\) from $M_k$ and then repeatedly performs the DMS selection process ($SelectMS$), the feasible module match procedure ($Match$), the insertion of the matched PCS ($Place$) and the update of \(DMSs\) ($RemoveMS$ \& $UpdateMS$) until it is empty.



In each iteration,  the \(\operatorname{SelectMS}\) operator gets a selected DMS \(\widehat{S}\) from the current set \(DMSs\) following a priority-driven rule. Regions closer to the lower-left corner of the \emph{PANEL} are given higher priority because they help construct a compact layout from the \emph{PANEL} origin. Boundary-adjacent regions are then preferred over interior fragmented regions, since they help maintain a more regular remaining space structure and reduce unnecessary fragmentation. Fragmented interior spaces are assigned lower priority and are considered only when they can provide feasible placement opportunities. When multiple feasible maximal spaces remain, the selection priority is determined by both geometric compactness and potential utilization improvement.
After selecting \(\widehat{S}\), the matching function \(\operatorname{Match}\) searches the candidate PCS set \(\mathcal{C}\) for a module \(\widehat{M}\) that can be placed in \(\widehat{S}\). 

If no candidate PCS or PCS group in $\mathcal{C}$ can be matched with the selected DMS $\widehat{S}$, this space is removed from \(DMSs\) by \(\operatorname{RemoveMS}\). 
Otherwise, the matched module \(\widehat{M}\) is placed into the selected DMS \(\widehat{S}\) by \(\operatorname{Place}\), and the current \emph{PANEL} layout is updated. When multiple feasible candidates exist, the candidate that provides a higher utilization gain and produces less residual unused space is selected.

After placement, $\widehat{M}$ is removed from the candidate set $\mathcal{C}$, and $\operatorname{UpdateMS}$ refreshes $DMSs$ using the split--merge--filter strategy. 
The iteration terminates when no available dynamic maximal space remains. The final output is the completed \emph{PANEL} layout, which satisfies the non-overlap, minimum separation, and \emph{PANEL} boundary constraints while aiming to achieve high utilization.
\begin{algorithm}[!ht]
\caption{$UH\_DMS(M_k,s,\mathcal{P})$}
\label{alg:msu_panel_heuristic}
\textbf{Input:} PCS (group) $M_k$, separation $s$, \emph{PANEL} $\mathcal{P}=(W,H)$\\
\textbf{Output:} panel layout $layout$
\begin{algorithmic}[1]

    \State Initialize $layout = \emptyset$, $U = 0$, $DMSs = \mathcal{P}$;
    \State $\mathcal{C} = \operatorname{InitCand}(M_k)$;

    \While{$DMSs\neq\emptyset$}
        \State $\widehat{S} = \operatorname{SelectMS}(DMS,\mathcal{C},layout)$;
        \State $\widehat{M} = \operatorname{Match}(\widehat{S},\mathcal{C},layout,s)$;

        \If{$\widehat{M}=\emptyset$}
            \State $DMSs = \operatorname{RemoveMS}(DMS,\widehat{S})$;
        \Else
        \State $layout = \operatorname{Place}(layout,\widehat{M},\widehat{S})$;
        \State $\mathcal{C}=\mathcal{C}\backslash \widehat{M}$;
        \State $DMSs = \operatorname{UpdateMS}(DMSs,\widehat{S},\widehat{M},s,\mathcal{C})$;
        \EndIf

    \EndWhile

    \State \Return $layout$
\end{algorithmic}
\end{algorithm}

\section{Experiments}
\label{sec:computational experiments}
To evaluate the performance of the proposed panelization algorithm, numerical comparison is performed by benchmark instances.
The algorithm was implemented in C++. All experiments were conducted on a desktop computer equipped with an Intel Core i5-13400F CPU and 32 GB RAM, running Windows 10 Professional 64-bit operating system. No GPU acceleration is used, and all numerical tests are executed under single-threaded mode to guarantee fairness in performance comparison.

\subsection{Benchmark instances}
The benchmark instances are collected from real industrial PCB panelization tasks covering a variety of practical production scenarios with diverse geometric characteristics and layout complexities. Each PCB is represented as a polygonal contour consisting of straight edges and circular arcs, and the structural complexity of each instance is characterized by the number of components $N_c$, the number of straight edges $N_e$, the number of circular arcs $N_a$, and the total number of vertices $N_v$. The benchmark set contains 22 PCB cases ranging from simple layouts to highly irregular industrial boards with dense geometric structures. These scenarios impose different panel sizes, layout preferences, and processing requirements, which requires the panelization method to remain adaptable across various industrial settings. Therefore, the selected benchmark instances are not limited to abstract packing tests, but are intended to evaluate whether the proposed method can generate compact, high-utilization, and production-oriented panel layouts for practical PCB manufacturing, thereby providing a comprehensive evaluation environment for PCB panelization algorithms. Detailed characteristics of the benchmark instances are summarized in Table~\ref{tab:benchmark}.


\begin{table}[!htp]
\centering
\caption{Characteristics of the benchmark instances.}
\label{tab:benchmark}
\resizebox{\linewidth}{!}{
\begin{tabular}{lcccc@{\hspace{1.5em}}|lcccc}
\toprule
\textbf{Dataset}
& \textbf{$N_c$} & \textbf{$N_e$} & \textbf{$N_a$} & \textbf{$N_v$}
& \textbf{Dataset}
& \textbf{$N_c$} & \textbf{$N_e$} & \textbf{$N_a$} & \textbf{$N_v$} \\
\midrule
case1  & 12  & 25 & 25 & 100 & case12 & 444 & 4  & 4  & 16  \\
case2  & 32  & 47 & 48 & 190 & case13 & 210 & 71 & 75 & 292 \\
case3  & 22  & 25 & 25 & 100 & case14 & 144 & 15 & 16 & 62  \\
case4  & 40  & 39 & 48 & 174 & case15 & 27  & 42 & 12 & 108 \\
case5  & 12  & 31 & 31 & 128 & case16 & 320 & 26 & 26 & 104 \\
case6  & 12  & 20 & 15 & 70  & case17 & 144 & 32 & 38 & 140 \\
case7  & 40  & 16 & 16 & 64  & case18 & 324 & 17 & 22 & 78  \\
case8  & 84  & 17 & 21 & 76  & case19 & 42  & 40 & 38 & 156 \\
case9  & 24  & 21 & 19 & 80  & case20 & 364 & 19 & 17 & 72  \\
case10 & 48  & 21 & 21 & 84  & case21 & 20  & 27 & 27 & 108 \\
case11 & 168 & 11 & 14 & 50  & case22 & 20  & 89 & 6  & 190 \\
\bottomrule
\end{tabular}}
\end{table}

\subsection{Performance Comparison with Selected Algorithms}

The proposed panelization algorithm is compared with five representative two-dimensional irregular packing algorithms: {\color{red}DTM~\cite{cherri2016robust}},NDTM~\cite{pantoja2024normalized}, NFP-SADE~\cite{lou2025efficient}, Jaguars~\cite{gardeyn2025decoupling}, and Sparrow~\cite{gardeyn2025open}. DTM~\cite{cherri2016robust} and NDTM~\cite{pantoja2024normalized} formulates a mixed-integer linear programming (MILP) model by stating the non-overlap constraints based on direct trigonometry and the normalized variant, and the proposed MILPs are then addressed by CPLEX. NFP-SADE~\cite{lou2025efficient} combines no-fit polygon modeling with a self-adaptive differential evolution strategy to improve nesting efficiency. Jaguars~\cite{gardeyn2025decoupling} adopts a geometry-decoupled collision detection mechanism for irregular packing, and Sparrow~\cite{gardeyn2025open} serves as an open-source constructive heuristic based on iterative collision removal. These abbreviated algoSsrithm names are used consistently in the following comparison tables.

Performance comparison is based on the layout utilization and the total running time. The utilization U is calculated as the ratio of the total polygonal area of all placed modules to the \emph{PANEL} area, and the running time T is recorded as the CPU time. 
For the compared meta-heuristic algorithms, each benchmark instance is executed ten independent times to reduce the influence of stochastic variability. The layouts produced by all methods are further validated through a unified geometric collision detection engine to ensure consistent feasibility checks and to avoid potential discrepancies caused by method-specific geometric handling.

\subsubsection{Experimental settings}

Since the compared algorithms only work exclusively on PCB modules with polygonal representation, every circular arc is converted into an edge composed of ten uniformly spaced segments. All algorithms are evaluated using the same fixed \emph{PANEL} width $W$ for each benchmark case, and the separation parameter is set as $s$ = 0 across all benchmark cases because the baseline methods do not support non-zero parametric setting of the minimum separation constraint. 
With the parameter settings presented in Tab~\ref{tab:experimental_settings} , each baseline algorithm is executed using the parameter configuration recommended in its original publication.
\begin{table}[!htp]
\centering
\caption{Experimental settings for performance comparison.}
\label{tab:experimental_settings}
\begin{tabular}{ll}
\hline
\textbf{Setting} & \textbf{Value} \\
\hline
Geometric representation & Polygonal representation \\
Arc approximation & 10 segments per circular arc \\
\emph{PANEL} width \(W\) & 220--250 \\
Separation \(s\) & 0 \\
Independent runs & 10 \\
\hline
\end{tabular}
\end{table}

\subsubsection{Results Comparison}

{\color{red}
\begin{table*}[!htp]
\centering
\caption{Numerical results of the compared algorithms on 22 benchmark cases.}
\label{tab:experimental_results}
\resizebox{\linewidth}{!}{
\begin{tabular}{l c c c c c c c c c c c c}
\toprule
\multirow{2}{*}{\textbf{Datasets}}
& \multicolumn{2}{c}{\textbf{DE-DCILS}}
& \multicolumn{2}{c}{\textbf{Sparrow}}
& \multicolumn{2}{c}{\textbf{Jaguars}}
& \multicolumn{2}{c}{\textbf{NFP-SADE}}
& \multicolumn{2}{c}{\textbf{NDTM}}
& \multicolumn{2}{c}{\textbf{DTM}}\\
\cmidrule(lr){2-3} \cmidrule(lr){4-5} \cmidrule(lr){6-7} \cmidrule(lr){8-9} \cmidrule(lr){10-11} \cmidrule(lr){12-13}
& \textbf{U (\%)} & \textbf{T (s)}
& \textbf{U (\%)} & \textbf{T (s)}
& \textbf{U (\%)} & \textbf{T (s)}
& \textbf{U (\%)} & \textbf{T (s)}
& \textbf{U (\%)} & \textbf{T (s)}
& \textbf{U (\%)} & \textbf{T (s)} \\
\midrule
case1   & 64.25  & 14.18  & 44.89 & 30 & 35.97  & 30 & 35.06  & 1.98   & \textbf{70.18}  & 40.1143  & 52.95  & 50.14    \\
case2  & \textbf{38.91}  & 29.57  & 27.10  & 30 & 30.01  & 30 & 32.86  & 64.77  & *      & 3600     & *      & 3600     \\
case3  & \textbf{77.66}  & 34.87  & 61.54 & 30 & 52.40  & 30 & 64.33  & 8.42   & 75.61  & 1200.3   & 73.91  & 1802.33  \\
case4   & 37.16  & 24.67  & \textbf{38.85} & 30 & 33.82  & 30 & 34.76  & 9.96   & 29.18  & 802.37   & 30.69  & 2004.31  \\
case5   & 64.43  & 27.83  & 44.03 & 30 & 39.05  & 30 & 40.20   & 5.86   & 62.22  & 1002.3   & \textbf{72.61} & 1802.19  \\
case6  & \textbf{70.18}  & 22.40   & 49.15 & 30 & 52.06  & 30 & 42.16  & 2.85   & 45.47  & 600      & 47.53  & 2020.95  \\
case7   & \textbf{71.53}  & 5.20    & 70.89 & 30 & 63.12  & 30 & 65.34  & 4.03   & 66.09  & 76.81    & 50.62  & 1200.67  \\
case8   & \textbf{78.13}  & 6.82   & 77.53 & 30 & 71.57  & 30 & 63.50   & 5.93   & 66.70   & 1002     & *      & 3600     \\
case9   & 55.27  & 25.96  & 46.85 & 30 & 35.03  & 30 & 40.95  & 3.09   & 71.70   & 1804.94  & \textbf{76.36}  & 1203.67  \\
case10   & \textbf{75.78}  & 16.54  & 57.46 & 30 & 56.88  & 30 & 51.55  & 6.17   & 43.52  & 1205.9   & 43.52  & 1203.8   \\
case11   & \textbf{87.17}  & 4.29   & 71.78 & 30 & 65.71  & 30 & 68.68  & 13.08  & 35.13  & 1204.29  & 37.67  & 1200.58  \\
case12   & \textbf{98.79}  & 3.66   & 96.60  & 30 & 89.57  & 30 & 94.20   & 25.933 & 66.60   & 1000.9   & *      & 3600     \\
case13  & \textbf{33.33}  & 58.35  & 29.44 & 30 & 26.85  & 30 & 24.45  & 91.05  & 31.48  & 3600.91  & 17.57  & 3000.72  \\
case14  & 71.44  & 5.89   & 70.53 & 30 & 67.76  & 30 & 67.13  & 10.52  & 74.60   & 1106.07  & \textbf{80.26}  & 1200.28  \\
case15  & \textbf{85.39}  & 16.73  & 71.26 & 30 & 67.97  & 30 & 56.56  & 3.04   & 82.15  & 909.707  & 76.85  & 72.78    \\
case16  & \textbf{58.02}  & 16.71  & 57.85 & 30 & 53.61  & 30 & 43.68  & 37.23  & 54.86  & 200.55   & *      & 3600     \\
case17  & 70.13  & 25.34  & 68.17 & 30 & 64.43  & 30 & 62.29  & 17.61  & 70.18  & 1200.67  & \textbf{83.21}  & 3602.41  \\
case18  & \textbf{66.02}  & 7.42   & 62.39 & 30 & 60.35  & 30 & 63.08  & 65.01  & *      & 3600     & *      & 3600     \\
case19  & 91.49  & 158.37 & 64.30  & 30 & 63.62  & 30 & 91.02  & 6.78   & \textbf{96.92}  & 1200.08  & 90.37  & 2000.46  \\
case20  & \textbf{73.93}  & 8.36   & 69.36 & 30 & 65.80   & 30 & 67.47  & 54.03  & 70.02  & 1000.03  & 65.34  & 3604.78  \\
case21  & 75.26  & 12.37  & 57.34 & 30 & 53.74  & 30 & 55.70   & 2.29   & \textbf{87.41}  & 600      & 87.34  & 1200.64  \\
case22  & 87.55  & 83.44  & 80.49 & 30 & 61.84  & 30 & 71.52  & 2.31   & \textbf{100}    & 208      & \textbf{100}    & 88.78    \\
\midrule
Average & \textbf{69.63} & 27.68  & 59.90  & 30 & 55.05 & 30 & 56.20 & 20.09 & 59.091 & 1234.82 & 49.4   & 2057.25\\
\bottomrule
\multicolumn{13}{l}{\footnotesize \textcolor{black}{``*'' denotes that the algorithm fails to obtain a valid result.}}
\end{tabular}}
\end{table*}

Table~\ref{tab:experimental_results} summarizes the performance of the proposed DE-DCILS and five comparison methods in 22 realistic PCB panelization cases. From the perspective of space utilization, our approach shows a clear overall advantage. It achieves the highest utilization in 13 cases and ranks within the top two in 17 of the 22 cases. In particular, DE-DCILS achieves clear utilization gains over the three heuristic baselines, Sparrow, Jaguars, and NFP-SADE, in cases such as case6, case10, case11, and case15. DE-DCILS outperforms Sparrow in 21 cases and both Jaguars and NFP-SADE in all 22 cases. These results indicate that the proposed DE-DCILS effectively handles the complex non-convex boundaries of PCB modules and improves packing compactness.

NFP-SADE achieves the lowest average runtime of 20.09 s, compared with 27.68 s for DE-DCILS. However, DE-DCILS achieves higher utilization than NFP-SADE in all 22 benchmark cases. Although the DE-based angle exploration and DCILS perturbation introduce additional computational overhead, they provide substantial improvements in layout quality, indicating a reasonable trade-off between computational cost and solution quality.

NDTM and DTM achieve higher utilization than DE-DCILS in seven and six cases, but at the expense of substantially higher computational costs. In particular, they require considerably longer runtime on complex cases such as  case5, case9, case14, and case17. These observations indicate that DE-DCILS achieves a favorable balance between packing quality and computational efficiency. Its stable performance across diverse geometric settings further suggests its suitability for practical PCB panelization scenarios where both utilization and computational predictability are important.}

{\color{blue}
\begin{table*}[!t]
\centering
\caption{Statistical results of space utilization obtained by four compared algorithms.}
\label{tab:best_mean_std}
\scriptsize
\setlength{\tabcolsep}{3.2pt}
\renewcommand{\arraystretch}{1.05}
\resizebox{\textwidth}{!}{
\begin{tabular}{lcccccccc}
\toprule
& \multicolumn{2}{c}{\textbf{DE-DCILS}}
& \multicolumn{2}{c}{\textbf{Sparrow}}
& \multicolumn{2}{c}{\textbf{Jaguars}}
& \multicolumn{2}{c}{\textbf{NFP-SADE}} \\
\cmidrule(lr){2-3}
\cmidrule(lr){4-5}
\cmidrule(lr){6-7}
\cmidrule(lr){8-9}
\textbf{Case}
& \textbf{Best} & \textbf{Mean $\pm$ Std}
& \textbf{Best} & \textbf{Mean $\pm$ Std}
& \textbf{Best} & \textbf{Mean $\pm$ Std}
& \textbf{Best} & \textbf{Mean $\pm$ Std} \\
\midrule
case1
& \textbf{75.30} & $\mathbf{64.25 \pm 4.97}$
& 45.66 & $44.89 \pm 1.39$
& 35.98 & $35.97 \pm 0.00$
& 39.44 & $35.06 \pm 2.73$ \\
case2
& \textbf{40.17} & $\mathbf{38.91 \pm 0.75}$
& 28.14 & $27.21 \pm 0.65$
& 37.49 & $30.01 \pm 2.76$
& 36.68 & $32.86 \pm 1.41$ \\
case3
& \textbf{83.48} & $\mathbf{77.66 \pm 5.50}$
& 62.43 & $61.54 \pm 0.57$
& 58.02 & $52.40 \pm 2.11$
& 77.51 & $64.33 \pm 6.33$ \\
case4
& 38.41 & $37.16 \pm 0.89$
& \textbf{41.77} & $\mathbf{38.85 \pm 3.90}$
& 38.80 & $33.82 \pm 1.80$
& 38.30 & $34.76 \pm 1.34$ \\
case5
& \textbf{75.72} & $\mathbf{64.43 \pm 4.68}$
& 44.36 & $44.03 \pm 0.64$
& 41.30 & $39.05 \pm 2.38$
& 46.60 & $40.20 \pm 2.99$ \\
case6
& \textbf{73.01} & $\mathbf{70.18 \pm 2.36}$
& 57.15 & $49.15 \pm 7.46$
& 66.50 & $52.06 \pm 5.31$
& 43.59 & $42.16 \pm 1.13$ \\
case7
& \textbf{75.45} & $\mathbf{71.53 \pm 3.61}$
& 72.06 & $70.89 \pm 0.55$
& 66.08 & $63.12 \pm 1.61$
& 66.17 & $65.34 \pm 1.16$ \\
case8
& \textbf{82.65} & $\mathbf{78.13 \pm 3.56}$
& 81.76 & $77.53 \pm 1.99$
& 71.58 & $71.57 \pm 0.00$
& 70.69 & $63.50 \pm 6.07$ \\
case9
& \textbf{59.44} & $\mathbf{55.27 \pm 1.57}$
& 46.86 & $46.85 \pm 0.00$
& 35.03 & $35.03 \pm 0.03$
& 47.12 & $40.95 \pm 2.87$ \\
case10
& \textbf{88.24} & $\mathbf{75.78 \pm 7.02}$
& 57.48 & $57.46 \pm 0.01$
& 57.47 & $56.88 \pm 0.77$
& 59.07 & $51.55 \pm 9.28$ \\
case11
& \textbf{94.34} & $\mathbf{87.17 \pm 4.07}$
& 73.11 & $71.78 \pm 0.64$
& 71.19 & $65.71 \pm 5.19$
& 79.03 & $68.68 \pm 5.62$ \\
case12
& \textbf{100} & $\mathbf{98.79 \pm 0.84}$
& 96.60 & $96.60 \pm 0.00$
& 89.57 & $89.57 \pm 0.32$
& 96.73 & $94.20 \pm 2.22$ \\
case13
& \textbf{40.27} & $\mathbf{33.33 \pm 3.79}$
& 29.44 & $29.44 \pm 0.00$
& 26.85 & $26.85 \pm 0.00$
& 25.86 & $24.45 \pm 1.84$ \\
case14
& \textbf{76.51} & $\mathbf{71.44 \pm 3.61}$
& 73.21 & $70.53 \pm 1.14$
& 67.76 & $67.76 \pm 0.00$
& 68.50 & $67.13 \pm 1.01$ \\
case15
& \textbf{88.40} & $\mathbf{85.39 \pm 1.79}$
& 71.49 & $71.26 \pm 0.32$
& 67.97 & $67.97 \pm 0.01$
& 59.52 & $56.56 \pm 1.44$ \\
case16
& \textbf{60.73} & $\mathbf{58.02 \pm 1.68}$
& 59.03 & $57.85 \pm 0.97$
& 59.60 & $53.61 \pm 5.26$
& 47.22 & $43.68 \pm 2.90$ \\
case17
& 71.84 & $\mathbf{70.13 \pm 2.52}$
& 72.26 & $68.17 \pm 1.62$
& \textbf{73.64} & $64.43 \pm 5.00$
& 69.59 & $62.29 \pm 2.65$ \\
case18
& \textbf{69.42} & $\mathbf{66.02 \pm 2.04}$
& 63.88 & $62.39 \pm 2.04$
& 66.25 & $60.35 \pm 4.95$
& 65.53 & $63.08 \pm 1.31$ \\
case19
& \textbf{95.87} & $\mathbf{91.49 \pm 2.28}$
& 64.40 & $64.30 \pm 0.03$
& 63.62 & $63.62 \pm 0.00$
& 92.09 & $91.02 \pm 1.35$ \\
case20
& \textbf{75.69} & $\mathbf{73.93 \pm 1.51}$
& 69.97 & $69.36 \pm 0.40$
& 74.93 & $65.80 \pm 3.59$
& 71.94 & $67.47 \pm 3.81$ \\
case21
& \textbf{78.74} & $\mathbf{75.26 \pm 2.23}$
& 57.35 & $57.34 \pm 0.00$
& 60.31 & $53.74 \pm 4.17$
& 58.56 & $55.70 \pm 2.95$ \\
case22
& \textbf{91.36} & $\mathbf{87.55 \pm 3.22}$
& 80.49 & $80.49 \pm 0.01$
& 61.84 & $61.84 \pm 0.00$
& 86.75 & $71.52 \pm 6.09$ \\

\midrule
\textbf{Average}
& \textbf{74.32} & $\mathbf{69.63 \pm 2.93}$
& 61.31 & $59.9 \pm 1.11$
& 58.72 & $55.05 \pm 2.06$
& 61.20 & $56.20 \pm 3.11$ \\
\bottomrule
\end{tabular}
}
\end{table*}

Since DE-DCILS, Sparrow, Jaguars, and NFP-SADE are stochastic optimization algorithms, the best results and the mean values with standard deviations of space utilization are further reported in Table~\ref{tab:best_mean_std} to evaluate their solution quality and robustness. As shown in Table~\ref{tab:best_mean_std}, DE-DCILS achieves the best results in most benchmark cases, obtaining the highest best utilization in 20 out of the 22 cases among the four stochastic algorithms. Moreover, DE-DCILS maintains relatively small standard deviations in most cases, indicating that the proposed method can consistently obtain high-quality solutions with good robustness across different PCB panelization scenarios. Moreover, DE-DCILS obtains the highest mean utilization in 21 out of the 22 benchmark cases, demonstrating its superior solution quality and robustness across different PCB panelization scenarios.

\begin{table}[!t]
\centering
\caption{Wilcoxon rank-sum test between DE-DCILS and the competing algorithms.}
\label{tab:ranksum}
\footnotesize
\setlength{\tabcolsep}{5pt}
\renewcommand{\arraystretch}{1.05}
\begin{tabular}{lccc}
\toprule
\textbf{Case}
& \textbf{Sparrow}
& \textbf{Jaguars}
& \textbf{NFP-SADE} \\
\midrule
case1
& $1.707\mathrm{E}{-04}$ ($+$)
& $1.278\mathrm{E}{-04}$ ($+$)
& $1.766\mathrm{E}{-04}$ ($+$) \\
case2
& $1.786\mathrm{E}{-04}$ ($+$)
& $2.396\mathrm{E}{-04}$ ($+$)
& $1.786\mathrm{E}{-04}$ ($+$) \\
case3
& $1.827\mathrm{E}{-04}$ ($+$)
& $1.827\mathrm{E}{-04}$ ($+$)
& $1.315\mathrm{E}{-03}$ ($+$) \\
case4
& $2.827\mathrm{E}{-03}$ ($-$)
& $2.827\mathrm{E}{-03}$ ($+$)
& $1.572\mathrm{E}{-03}$ ($+$) \\
case5
& $1.817\mathrm{E}{-04}$ ($+$)
& $1.806\mathrm{E}{-04}$ ($+$)
& $1.817\mathrm{E}{-04}$ ($+$) \\
case6
& $1.796\mathrm{E}{-04}$ ($+$)
& $2.461\mathrm{E}{-04}$ ($+$)
& $1.827\mathrm{E}{-04}$ ($+$) \\
case7
& $3.958\mathrm{E}{-02}$ ($+$)
& $5.555\mathrm{E}{-04}$ ($+$)
& $2.037\mathrm{E}{-03}$ ($+$) \\
case8
& $5.690\mathrm{E}{-01}$ ($=$)
& $1.286\mathrm{E}{-04}$ ($+$)
& $1.766\mathrm{E}{-04}$ ($+$) \\
case9
& $1.100\mathrm{E}{-04}$ ($+$)
& $8.745\mathrm{E}{-05}$ ($+$)
& $1.827\mathrm{E}{-04}$ ($+$) \\
case10
& $1.649\mathrm{E}{-04}$ ($+$)
& $1.727\mathrm{E}{-04}$ ($+$)
& $1.817\mathrm{E}{-04}$ ($+$) \\
case11
& $1.827\mathrm{E}{-04}$ ($+$)
& $1.827\mathrm{E}{-04}$ ($+$)
& $1.776\mathrm{E}{-04}$ ($+$) \\
case12
& $6.340\mathrm{E}{-05}$ ($+$)
& $1.707\mathrm{E}{-04}$ ($+$)
& $1.806\mathrm{E}{-04}$ ($+$) \\
case13
& $1.421\mathrm{E}{-03}$ ($+$)
& $6.386\mathrm{E}{-05}$ ($+$)
& $1.827\mathrm{E}{-04}$ ($+$) \\
case14
& $2.123\mathrm{E}{-01}$ ($=$)
& $1.153\mathrm{E}{-01}$ ($=$)
& $2.113\mathrm{E}{-02}$ ($+$) \\
case15
& $1.806\mathrm{E}{-04}$ ($+$)
& $1.107\mathrm{E}{-04}$ ($+$)
& $1.827\mathrm{E}{-04}$ ($+$) \\
case16
& $9.698\mathrm{E}{-01}$ ($=$)
& $6.392\mathrm{E}{-02}$ ($=$)
& $1.827\mathrm{E}{-04}$ ($+$) \\
case17
& $2.109\mathrm{E}{-02}$ ($+$)
& $7.285\mathrm{E}{-03}$ ($+$)
& $2.435\mathrm{E}{-04}$ ($+$) \\
case18
& $4.375\mathrm{E}{-04}$ ($+$)
& $2.575\mathrm{E}{-02}$ ($+$)
& $2.202\mathrm{E}{-03}$ ($+$) \\
case19
& $1.494\mathrm{E}{-04}$ ($+$)
& $6.386\mathrm{E}{-05}$ ($+$)
& $3.445\mathrm{E}{-01}$ ($=$) \\
case20
& $1.827\mathrm{E}{-04}$ ($+$)
& $1.315\mathrm{E}{-03}$ ($+$)
& $2.461\mathrm{E}{-04}$ ($+$) \\
case21
& $1.286\mathrm{E}{-04}$ ($+$)
& $1.630\mathrm{E}{-04}$ ($+$)
& $1.817\mathrm{E}{-04}$ ($+$) \\
case22
& $1.408\mathrm{E}{-04}$ ($+$)
& $6.386\mathrm{E}{-05}$ ($+$)
& $3.298\mathrm{E}{-04}$ ($+$) \\
\midrule
\textbf{$+/-/=$}
& \textbf{18/1/3}
& \textbf{20/0/2}
& \textbf{21/0/1} \\
\bottomrule
\end{tabular}
\end{table}

To further evaluate the statistical significance of the differences in space utilization, two-sided Wilcoxon rank-sum tests are conducted between DE-DCILS and each of the three competing stochastic algorithms for each benchmark case. Specifically, the ten space utilization values obtained from ten independent runs of each algorithm are used as samples for pairwise tests, with a significance level of 0.05. The corresponding p-values and the comparison results are presented in Table~\ref{tab:ranksum}, where (+) indicates that DE-DCILS achieves greater utilization with $(p<0.05)$, (-) indicates that DE-DCILS achieves lower utilization with $(p<0.05)$, and (=) indicates that there is no statistically significant difference with $(p\geq0.05)$. As summarized in the last row of Table~\ref{tab:ranksum}, the numbers of (+/-/=) cases are 18/1/3 against Sparrow, 20/0/2 against Jaguars, and 21/0/1 against NFP-SADE. DE-DCILS achieves significantly higher space utilization than Sparrow, Jaguars and NFP-SADE in 18, 20 and 21 of the 22 benchmark cases, demonstrating that its utilization advantage is statistically supported in most benchmark instances.
}

\subsection{Results Based on Various Paneling Settings}
\begin{figure}[!htbp]
\centering
\begin{minipage}{0.47\linewidth}
    \centering
    \includegraphics[width=\linewidth, height=3.2cm, keepaspectratio=false]{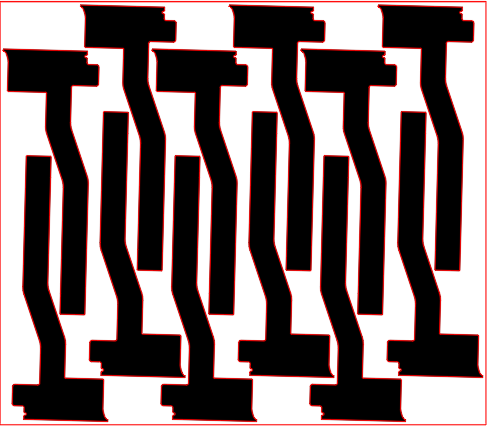}
    \subcaption{Case 1}
    \label{fig:51709figure}
\end{minipage}
\hfill
\begin{minipage}{0.47\linewidth}
    \centering
    \includegraphics[width=\linewidth, height=3.2cm, keepaspectratio=false]{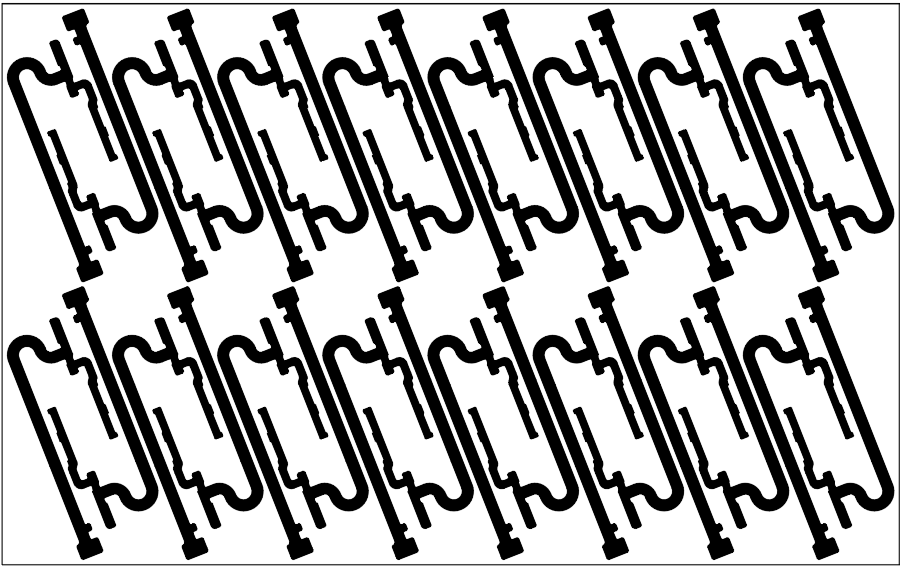}
    \subcaption{Case 2}
    \label{fig:53576figure}
\end{minipage}

\vspace{0.8em}

\begin{minipage}{0.47\linewidth}
    \centering
    \includegraphics[width=\linewidth, height=3.2cm, keepaspectratio=false]{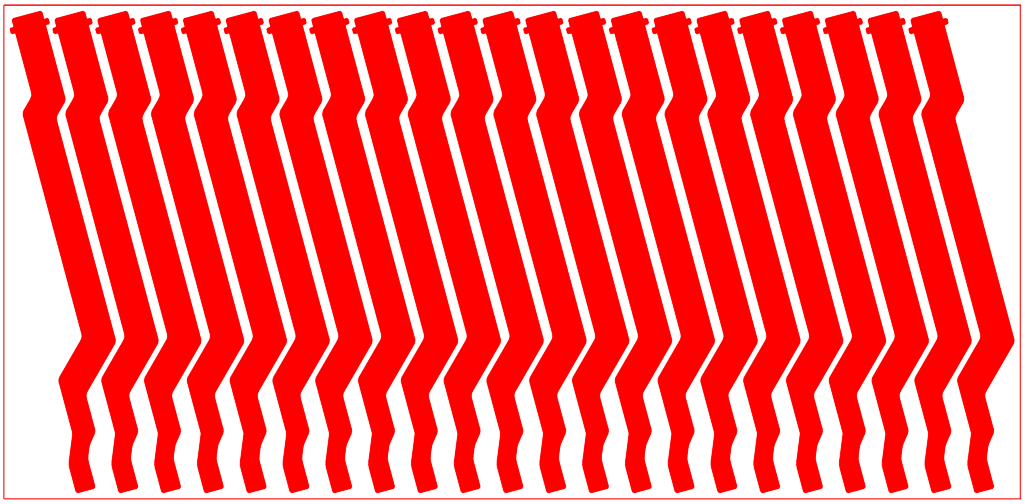}
    \subcaption{Case 3}
    \label{fig:54042figure}
\end{minipage}
\hfill
\begin{minipage}{0.47\linewidth}
    \centering
    \includegraphics[width=\linewidth, height=3.2cm, keepaspectratio=false]{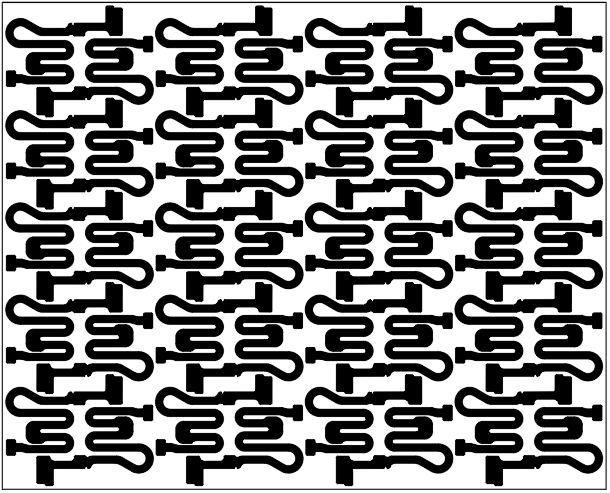}
    \subcaption{Case 4}
    \label{fig:48005figure}
\end{minipage}

\vspace{0.8em}

\begin{minipage}{0.47\linewidth}
    \centering
    \includegraphics[width=\linewidth, height=3.2cm, keepaspectratio=false]{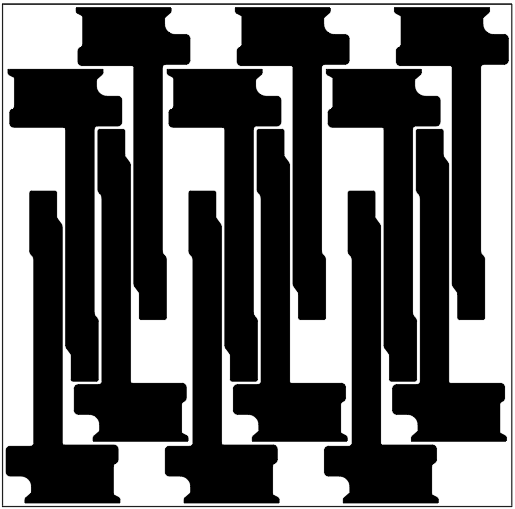}
    \subcaption{Case 5}
    \label{fig:48533figure}
\end{minipage}
\hfill
\begin{minipage}{0.47\linewidth}
    \centering
    \includegraphics[width=\linewidth, height=3.2cm, keepaspectratio=false]{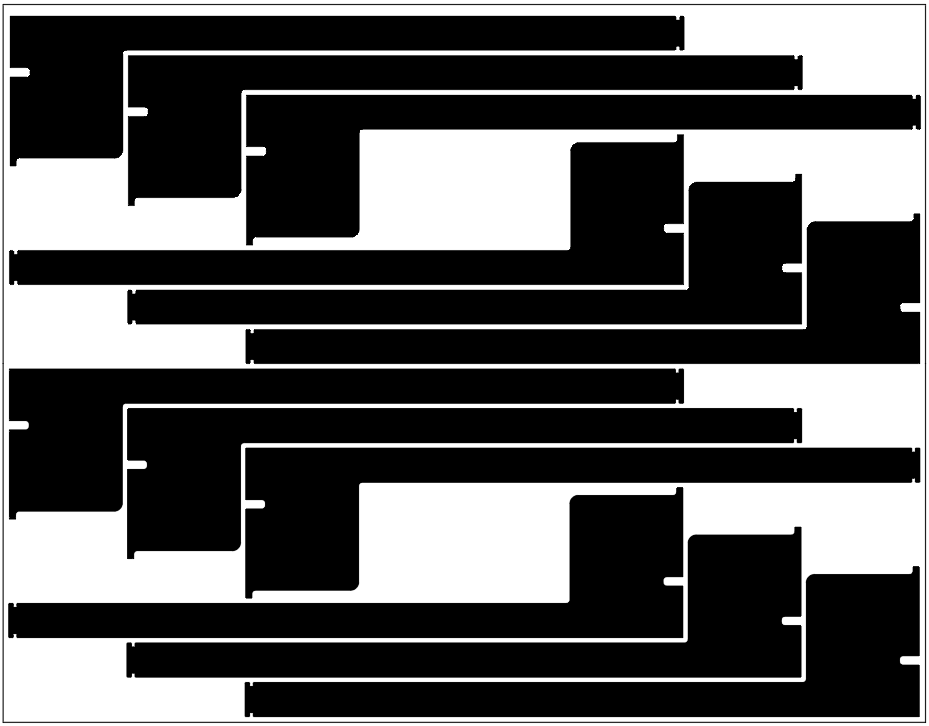}
    \subcaption{Case 6}
    \label{fig:54365figure}
\end{minipage}

\caption{Panelization illustrations of selected benchmark cases.}
\label{fig:all_six_figures}
\end{figure}

PCB panelization for manufacturing scenarios is usually based on a given separation $s$ and the length/width dimensions of the raw panel.
Due to space limitations, we present some of the invested panelized cases in Fig.~\ref{fig:all_six_figures}. As shown by Figs.~\ref{fig:51709figure},~\ref{fig:48533figure} and~\ref{fig:54365figure}, it combines multiple PCB modules into a single \emph{PANEL}, indicating its ability to incorporate various setting of \emph{PANEL} combination by effectively coordinating rotations and inter-module separation. Figs.~\ref{fig:53576figure},~\ref{fig:54042figure}, and~\ref{fig:48005figure} showcase several atypical or more challenging instances with irregular contour shapes and heterogeneous module dimensions, demonstrating that the method preserves geometric validity and produces stable packing structures without excessive fragmentation or inefficient void formation of complex geometric patterns.

Moreover, we validate the robustness of the proposed algorithm by investigating how the performance of DE-DCILS varies with different parameter configurations.

\begin{table}[htp] \centering \caption{Experiments under different separation conditions.} \label{tab:space_separation} \scriptsize \setlength{\tabcolsep}{3pt} \renewcommand{\arraystretch}{0.82}
\begin{tabular}{l c c c c c c} \toprule \multirow{2}{*}[-0.5ex]{\textbf{Datasets}}  & \multicolumn{2}{c}{\textbf{\(s = 0\)}} & \multicolumn{2}{c}{\textbf{\(s = 1.5\)}} & \multicolumn{2}{c}{\textbf{\(s = 5\)}} \\ \cmidrule(lr){2-3} \cmidrule(lr){4-5} \cmidrule(lr){6-7} &
\shortstack{\textbf{U (\%)}} & \shortstack{\textbf{T (s)}} & \shortstack{\textbf{U (\%)}} & \shortstack{\textbf{T (s)}} & \shortstack{\textbf{U (\%)}} & \shortstack{\textbf{T (s)}} \\ \midrule
case1    & \textbf{64.25}          & 12.16   & 61.77          & 13.03   & 46.82          & 17.64   \\
case2   & \textbf{38.91}          & 36.84   & 31.98          & 33.4    & 24.43          & 35.41   \\
case3   & \textbf{77.66}         & 33.37   & 64.53          & 34.48   & 46.56          & 19.45   \\
case4    & \textbf{38.74}          & 24.81   & 33.65          & 27.1    & 28.97          & 20.44   \\
case5    & 42.96          & 29.51   & \textbf{58.81}          & 23.74   & 49.61          & 24.53   \\
case6   & \textbf{70.18}          & 25.89   & 65.61          & 23.79   & 45.92          & 12.52   \\
case7    & \textbf{70.12}          & 7.34    & 66.93          & 7.95    & 59.37          & 6.5     \\
case8    & \textbf{76.8}           & 4.91    & 72.46          & 5.18    & 61.3           & 5.18    \\
case9    & 55.2           & 27.52   & \textbf{61.77}          & 21.63   & 38.25          & 12.8    \\
case10   & \textbf{75.78}          & 18.07   & 68.57          & 17.78   & 51.94          & 13.17   \\
case11    & \textbf{87.18}          & 4.18    & 72.67          & 3.92    & 50.51          & 4.96    \\
case12   & \textbf{98.8}           & 2.85    & 82             & 5.5     & 56.27          & 2.64    \\
case13   & \textbf{33.23}          & 45.49   & 13.81          & 53.94   & 19.12          & 58.81   \\
case14   & 64.97          & 6.3     & \textbf{67.86}          & 4.63    & 55.78          & 5.16    \\
case15   & \textbf{78.03}          & 15.81   & 74.17          & 19.19   & 66.34          & 15.56   \\
case16   & \textbf{56.94}          & 19.2    & 50.06          & 14.58   & 34.8           & 9.41    \\
case17   & \textbf{68.83}          & 22.42   & 59.13          & 17.56   & 38.75          & 19.76   \\
case18   & \textbf{66.02}          & 6.11    & 54.59          & 8.35    & 38.04          & 12.68   \\
case19   & \textbf{91.14}          & 161.1   & 78.85          & 150.79  & 62.4           & 159.93  \\
case20   & \textbf{74.89}          & 7.41    & 64.45          & 8.7     & 43.74          & 9.33    \\
case21   & \textbf{74.74}          & 17.19   & 74.34          & 15.3    & 66.52          & 13.57   \\
case22   & \textbf{89.27}          & 80      & 82.49          & 85.46   & 74.03          & 60.97  \\
\bottomrule
\end{tabular}
\end{table}

\subsubsection{Performance variation with separation setting}
To prevent damage or electrical interference caused by physical contact during the manufacturing process, a minimum separation constraint is required for PCB panelization oriented to fabrication. Therefore, the separation sensitivity experiment evaluates the impact of different separation settings on the panelization results, especially under high-density layout conditions.

{\color{blue}Performance variation is studied for separation settings $s=0$, $s=1.5$, and $s=5$, and the results are reported in Table~\ref{tab:space_separation} in terms of space utilization and computational time. The utilization decreases as the separation increases in most cases, while a few instances, such as case5, case9 and case14, exhibit non-monotonic variations. This is expected because increasing the required separation generally reduces the usable space available for placing PCB modules. Nevertheless, DE-DCILS generates feasible panelization results under all tested separation settings, demonstrating its ability to accommodate different manufacturing separation requirements.

The runtime of the proposed algorithm does not exhibit a consistent monotonic trend with increasing separation. For example, the runtime decreases as the separation increases in case6 and case9, whereas it increases in case1 and case20. This case-dependent behavior indicates that the separation setting affects both the feasible placement space and the complexity of the search process. A larger separation may reduce some tight local geometric interactions, but it can also reduce the usable free space and create more fragmented feasible regions, thereby increasing the computational effort required to identify feasible placements in some instances. The results show that the proposed method can accommodate different separation requirements, while the corresponding computational cost depends on the geometric characteristics of each PCB panelization case.}

\begin{table}[htp]
\centering
\caption{Experiments under different \emph{PANEL} configurations.}
\label{tab:panel_size}
\resizebox{\linewidth}{!}{
\begin{tabular}{lcccccccc}
\toprule
\textbf{Datasets}
& \multicolumn{2}{c}{\textbf{w=250, l=250}}
& \multicolumn{2}{c}{\textbf{w=250, l=400}}
& \multicolumn{2}{c}{\textbf{w=400, l=250}}
& \multicolumn{2}{c}{\textbf{w=400, l=400}} \\
\cmidrule(lr){2-3} \cmidrule(lr){4-5} \cmidrule(lr){6-7} \cmidrule(lr){8-9}
& \textbf{U (\%)} & \textbf{T (s)}
& \textbf{U (\%)} & \textbf{T (s)}
& \textbf{U (\%)} & \textbf{T (s)}
& \textbf{U (\%)} & \textbf{T (s)} \\
\midrule
case1    & \textbf{62.34}          & 13.6        & 61.77          & 13.9        & 61.88          & 14.26       & 61.61          & 13.82       \\
case2   & 32.68          & 31.84       & 31.98          & 31.63       & 34.57          & 35.87       & \textbf{34.89}          & 38.21       \\
case3   & 59.36          & 34.35       & 64.53          & 33.32       & 62.34          & 34.06       & \textbf{66.38}         & 34.59       \\
case4    & 33.89          & 23.45       & 33.65          & 23.19       & 35.66          & 27.59       & \textbf{35.74}          & 29.42       \\
case5    & 58.13          & 22.62       & \textbf{58.81}          & 22.7        & 55.13          & 23.02       & 58.33          & 23.56       \\
case6   & \textbf{66.21}          & 24.47       & 65.61          & 24.5        & 51.15          & 24.87       & 50.6           & 24.8        \\
case7    & 65.56          & 6.47        & 66.93          & 6.09        & 67.16          & 4.46        & \textbf{68.63}          & 4.79        \\
case8    & 72.38          & 5.17        & 72.46          & 5.47        & \textbf{73.06}          & 5.07        & 72.84          & 5.78        \\
case9    & 63.72          & 21.53       & 61.77          & 22.11       & 63.29          & 9.77        & \textbf{73.84}          & 10.37       \\
case10    & 68.4           & 17.99       & 68.57          & 18.2        & \textbf{70.29}         & 18.13       & 70.13          & 19.03       \\
case11    & 72.65          & 4.07        & 72.67          & 4.22        & 75.39          & 4.24        & \textbf{75.4}           & 4.68        \\
case12   & 81.87          & 5.75        & \textbf{82}             & 5.95        & 81.66          & 5.9         & 81.2           & 10.82       \\
case13   & 27.71          & 52.5        & 13.81          & 53.45       & \textbf{28.2}           & 40.89       & 28.14          & 44.08       \\
case14   & 65.35          & 4.67        & 67.86          & 4.75        & 64.12          & 5.13        & \textbf{74.98}          & 5.72        \\
case15  & 73.94          & 19.82       & \textbf{74.17}          & 19.8        & 74.03          & 15.8        & 73.95          & 15.78       \\
case16   & 50.17          & 13.84       & 50.06          & 14.44       & 52.03          & 15.14       & \textbf{52.22}          & 16.91       \\
case17   & 59.84          & 25.13       & 59.13          & 25.5        & 59.57          & 26.22       & \textbf{60.4}           & 27.72       \\
case18   & \textbf{54.7}           & 7.96        & 54.59          & 8.6         & 54.42          & 8.9         & 54.56          & 9.72        \\
case19   & 79.84          & 151.4       & 78.85          & 150.75      & \textbf{82.56}          & 325.9       & 81.1           & 336.4       \\
case20   & 64.71          & 8.62        & 64.45          & 9.13        & 65.08          & 9.56        & \textbf{65.48}          & 10.89       \\
case21   & \textbf{74.9}           & 15.71       & 74.34          & 15.6        & 72.54          & 15.99       & 72.51          & 16.26       \\
case22   & 80.37          & 85.71       & \textbf{82.49}          & 89.02       & 81.39          & 73.78       & 81.52          & 74.26 \\
\bottomrule
\end{tabular}}
\end{table}

\subsubsection{Performance variation with PANEL size}
Beyond the influence of separation, PCB manufacturers also control manufacturing costs by selecting \emph{PANEL} specifications. To validate the generalization of this algorithm on various \emph{PANEL} size, experiments are conducted with fixed separation and four \emph{PANEL} configurations defined by width–length pairs
\((w,l) \in \{250,400\}^2\).

As summarized in Table~\ref{tab:panel_size}, the influence of \emph{PANEL} dimensions on utilization is case-dependent rather than monotonic. Among the four configurations, $w=400$, $l=400$ achieves the highest average utilization of 63.38\% and obtains the best utilization in 10 of the 22 cases. However, enlarging the \emph{PANEL} does not always improve performance. For example, the two configurations $w=250$, $l=400$ and $w=400$, $l=250$ have the same area but produce considerably different utilization values in case6 and case13, indicating that the \emph{PANEL} aspect ratio also affects the resulting layout.

The computational time shows a similarly case-dependent variation. In some cases, enlarging the \emph{PANEL} increases the search effort, as observed in case19, whereas runtime decreases markedly in cases such as case9. These results suggest that the effects of \emph{PANEL} size and aspect ratio depend on their interaction with the geometric characteristics of the PCB modules, and therefore neither utilization nor runtime changes monotonically with increasing \emph{PANEL} dimensions.

\subsection{Weight Analysis and Ablation Study}
{\color{blue}
\subsubsection{Sensitivity analysis of evaluation-function weights}\label{SenAna}
To investigate how the  weights of \eqref{eq:fs} influence the ultimate results of the proposed panelization algorithm, we perform a weight analysis by comparing the utilization rate for four sets of weight settings. As defined in \eqref{eq:fs}, the first term is directly related to the total utilization rate, and preferred by a relatively large weight value. Additionally, three sets of settings are investigated to  demonstrate the weight sensitivity.
For comparison, the equal-weight setting $(1/3,1/3,1/3)$ is included as a baseline, and the corresponding utilization rates are reported in Table~\ref{tab:weight_sensitivity}.


\begin{table}[htp]
\centering
\caption{Utilization rates of the panalization results for varied weight settings.}
\label{tab:weight_sensitivity}
\scriptsize
\setlength{\tabcolsep}{3pt}
\renewcommand{\arraystretch}{1.0}
\begin{tabular}{lccccccc}
\toprule
\textbf{Weights}
& \textbf{case1}& \textbf{case2}& \textbf{case3}
& \textbf{case4}& \textbf{case5}& \textbf{case6}
& \textbf{Average} \\
&
\textbf{U (\%)}
& \textbf{U (\%)}& \textbf{U (\%)}& \textbf{U (\%)}
& \textbf{U (\%)}& \textbf{U (\%)}& \textbf{U (\%)} \\
\midrule
$(1/3,1/3,1/3)$
& 51.42 & 38.29 & 58.56 & 33.67 & 48.15 & 35.53 & 44.27 \\
$(0.40,0.24,0.36)$
& 52.87 & 38.77 & 67.77 & 34.68 & 48.78 & 48.38 & 48.54 \\
$(0.50,0.20,0.30)$
& \textbf{64.25}& \textbf{38.91}& \textbf{77.66}& 37.16
& \textbf{55.27}& \textbf{70.18}& \textbf{57.24} \\
$(0.60,0.16,0.24)$
& 60.56& 38.72& 72.06& \textbf{38.01}& 50.81& 61.54& 53.62 \\
\bottomrule
\end{tabular}

\end{table}

It is shown that the adopted setting $(0.50,0.20,0.30)$ achieves the highest utilization in five of the six tested cases and obtains the highest average utilization of 57.24\%. The average utilization increases from 44.27\% under the equal-weight setting to 48.54\% and 57.24\% as the weight of $S_{\mathrm{area}}$ increases to 0.4 and 0.5. However, further increasing the weight of $S_{\mathrm{area}}$ to 0.6 reduces the average utilization to 53.62\%, although a slightly higher utilization is obtained for case4. These results indicate that assigning a relatively larger weight to $S_{\mathrm{area}}$ is beneficial, whereas excessively emphasizing this term may weaken the complementary roles of $S_{\mathrm{edge}}$ and $S_{\mathrm{fit}}$. Moreover, it also demonstrates that the performance is not sensitive to the weight setting of \eqref{eq:fs}, and we set it as $(0.50,0.20,0.30)$ throughout this paper.}

\subsubsection{Analysis of DCILS and UH\_DMS}
\begin{table}[htp]
\centering
\caption{Ablation results of DCILS and $UH\_DMS$ on the benchmark cases.}
\label{tab:ablation}
\scriptsize
\setlength{\tabcolsep}{5pt}
\renewcommand{\arraystretch}{0.95}

\begin{tabular}{lccc}
\toprule
\textbf{Case}
& \textbf{w/o DCILS}
& \textbf{w/o UH\_DMS}
& \textbf{DE-DCILS} \\
&
\textbf{U (\%)}
& \textbf{U (\%)}
& \textbf{U (\%)} \\
\midrule
case1  & 31.88 & \textbf{37.93} & 37.16 \\
case2  & 64.56 & 68.51 & \textbf{71.53} \\
case3  & 64.88 & 73.57 & \textbf{78.13} \\
case4  & 51.06 & \textbf{58.52} & 55.27 \\
case5  & 56.79 & 59.33 & \textbf{64.43} \\
case6  & 56.85 & 62.49 & \textbf{64.25} \\
case7  & 62.4 & 68.22 & \textbf{75.78} \\
case8  & 60.34 & 75.29 & \textbf{87.17} \\
case9  & 68.4 & 94.65 & \textbf{98.79} \\
case10 & 23.36 & 26.36 & \textbf{33.33} \\
case11 & 64.3 & \textbf{76.2} & 71.44 \\
case12 & 69.46 & 75.46 & \textbf{85.39} \\
case13 & 29.88 & 35.46 & \textbf{38.91} \\
case14 & 73.67 & \textbf{79.51} & 77.66 \\
case15 & 40.21 & 57.16 & \textbf{58.02} \\
case16 & 56.68 & 66.31 & \textbf{70.13} \\
case17 & 47.94 & 60.1 & \textbf{66.02} \\
case18 & 59.67 & 67.83 & \textbf{70.18} \\
case19 & 56.78 & 72.45 & \textbf{91.49} \\
case20 & 51.29 & 68.61 & \textbf{73.93} \\
case21 & 69.28 & 73.12 & \textbf{75.26} \\
case22 & 77.91 & \textbf{89.43} & 87.55 \\
\midrule
\textbf{Average}
& 56.25
& 65.75
& \textbf{69.63} \\
\bottomrule
\end{tabular}
\end{table}

{\color{blue}
To evaluate the individual contributions of DCILS and $UH\_DMS$, two ablation variants are constructed while keeping the remaining algorithmic components and experimental settings unchanged. In the first variant, denoted as \emph{w/o DCILS}, the DCILS refinement is removed, and the feasible PCS combinations obtained after overlap elimination are directly used in the subsequent construction process. In the second variant, denoted as \emph{w/o $UH\_DMS$}, $UH\_DMS$ is replaced by the conventional bottom-left-fill (BLF) placement heuristic~\cite{burke2006bottom,chehrazad2022fast}, while the orientation information obtained by DE and the PCS combinations generated by DCILS are retained. The average utilization results on the 22 benchmark cases are reported in Table~\ref{tab:ablation}.

As shown in Table~\ref{tab:ablation}, removing DCILS results in lower utilization for all 22 benchmark cases. The average utilization decreases from 69.63\% for the complete DE-DCILS method to 56.25\% for the variant without DCILS. This consistent performance degradation indicates that the DCILS refinement plays an important role in improving the quality and compactness of the feasible PCS combinations before the final \emph{PANEL} construction.

Replacing $UH\_DMS$ with BLF also decreases the overall utilization. The complete DE-DCILS method achieves higher utilization than the BLF-based variant in 17 of the 22 benchmark cases, and its average utilization increases from 65.75\% to 69.63\%. Although the BLF-based variant obtains higher utilization in five cases, the overall results indicate that $UH\_DMS$ provides better performance across the benchmark set. This suggests that the dynamic maximal-space management and the split--merge--filter update strategy help utilize the remaining \emph{PANEL} space more effectively during the final layout construction.

The results demonstrate that DCILS and $UH\_DMS$ make complementary contributions to the proposed method. DCILS improves the quality of PCS combinations through local refinement, whereas $UH\_DMS$ further improves the utilization of the remaining space during final \emph{PANEL} construction.}

\section{Conclusion}
\label{sec:conclusion}
To address the challenge of optimally panelizing multiple PCB modules on a raw PCB board, this paper proposes a heuristic-based DE-DCILS algorithm that efficiently arranges PCB modules with non-convex complex boundary. It incorporates a nested optimizing approach: a differential evolution-based orientation optimization determines effective rotation angles for individual PCBs, wherein a double-level constraint iterated local search (DCILS) refines module layouts under strict separation constraints. Finally, a maximal space and utilization-based heuristic ($UH\_DMS$) further constructs the \emph{PANEL} layout to improve overall space utilization.

Experimental results on multiple PCB layouts demonstrate that the proposed method achieves high space utilization, maintains strict compliance with industrial separation requirements, and provides an efficient solution applicable to large scale panelization scenarios. Compared with conventional placement algorithms, the proposed approach reduces layout redundancy and produces compact and feasible module arrangements across different benchmark cases. Additional experiments with varying separation parameters and \emph{PANEL} dimensions further confirm the generality of the proposed algorithm, showing its stable performance in different manufacturing settings.

{\color{red}
Despite these promising results, the current study mainly focuses on homogeneous panelization, where PCB modules of the same type are arranged within a \emph{PANEL}. However, in some practical manufacturing scenarios, multiple PCB types with different geometries and production quantities may need to be jointly panelized, which introduces additional decisions regarding module composition, placement sequence, and spatial allocation. Extending the proposed framework to heterogeneous PCB panelization is therefore an important direction for future research. In particular, future work will investigate joint optimization strategies for the composition, orientations, and placements of different PCB types while maintaining the required separation and manufacturing constraints. Furthermore, adaptive or learning-based strategies can be incorporated to guide placement sequencing and search parameter adjustment, thus improving the scalability of the method for more diverse and large-scale industrial panelization problems.}
\bibliographystyle{elsarticle-num-names}
\bibliography{references}

@article{gardeyn2025decoupling,
  author  = {Gardeyn, Jeroen and Vanden Berghe, Greet and Wauters, Tony},
  title   = {Decoupling Geometry from Optimization in {2D} Irregular Cutting and Packing Problems: An Open-Source Collision Detection Engine},
  journal = {INFORMS Journal on Computing},
  year    = {2025},
  doi     = {10.1287/ijoc.2024.1025}
}

@article{gardeyn2025open,
  author  = {Gardeyn, Jeroen and Vanden Berghe, Greet and Wauters, Tony},
  title   = {An Open-Source Heuristic to Reboot {2D} Nesting Research},
  journal = {arXiv preprint arXiv:2509.13329},
  year    = {2025},
  doi     = {10.48550/arXiv.2509.13329}
}

@article{storn1997differential,
  author  = {Storn, Rainer and Price, Kenneth},
  title   = {Differential Evolution---A Simple and Efficient Heuristic for Global Optimization over Continuous Spaces},
  journal = {Journal of Global Optimization},
  volume  = {11},
  number  = {4},
  pages   = {341--359},
  year    = {1997},
}

@article{qin2015iterated,
  author  = {Qin, Tao and Peng, Bo and Benlic, Una and Cheng, T. C. E. and Wang, Yang and L{\"u}, Zhipeng},
  title   = {Iterated Local Search Based on Multi-Type Perturbation for Single-Machine Earliness/Tardiness Scheduling},
  journal = {Computers \& Operations Research},
  volume  = {61},
  pages   = {81--88},
  year    = {2015},
}

@article{lai1997developing,
  author  = {Lai, K. K. and Chan, Jimmy W. M.},
  title   = {Developing a Simulated Annealing Algorithm for the Cutting Stock Problem},
  journal = {Computers \& Industrial Engineering},
  volume  = {32},
  number  = {1},
  pages   = {115--127},
  year    = {1997},
}

@inproceedings{benlic2013study,
  author    = {Benlic, Una and Hao, Jin-Kao},
  title     = {A Study of Adaptive Perturbation Strategy for Iterated Local Search},
  booktitle = {Evolutionary Computation in Combinatorial Optimization},
  pages     = {61--72},
  year      = {2013},
  publisher = {Springer},
}

@inproceedings{spitz2024design,
  author       = {Spitz, David},
  title        = {Design for Manufacturability---Perspectives from a Manufacturing Engineer},
  booktitle    = {SMTA International},
  volume       = {26},
  pages        = {350--356},
  year         = {2024},
  organization = {Surface Mount Technology Association},
}

@article{lyczek2024review,
  author  = {{\L}yczek, Mateusz and Skarka, Wojciech},
  title   = {Review of Methods for {PCB} Panel Depanelization and Methods for Correct Assembly of Electronic Components on {PCB} Panels},
  journal = {Electronics},
  volume  = {13},
  number  = {7},
  pages   = {1255},
  year    = {2024},
}

@phdthesis{tester1999reduction,
  author  = {Tester, John T.},
  title   = {Reduction of Printed Circuit Card Placement Time Through the Implementation of Panelization},
  school  = {Virginia Tech},
  address = {Blacksburg, Virginia},
  year    = {1999},
  type    = {Doctoral dissertation},
}

@inproceedings{brakora2020project,
  author    = {Brakora, Karl and Jiao, Lihong Heidi},
  title     = {A Project-Based Printed Circuit Board ({PCB}) Electronics Course},
  booktitle = {2020 ASEE Virtual Annual Conference Content Access},
  year      = {2020},
  publisher = {ASEE Conferences},
}

@inproceedings{ou2024automatic,
  author       = {Ou, Zhaoting and Chen, Jienan and Zheng, Jie},
  title        = {An Automatic {PCB} Imposition Method Based on Reinforcement Learning},
  booktitle    = {2024 IEEE International Symposium on Circuits and Systems (ISCAS)},
  pages        = {1--5},
  year         = {2024},
  organization = {IEEE},
}

@article{agrawal1993minimising,
  author  = {Agrawal, P. K.},
  title   = {Minimising Trim Loss in Cutting Rectangular Blanks of a Single Size from a Rectangular Sheet Using Orthogonal Guillotine Cuts},
  journal = {European Journal of Operational Research},
  volume  = {64},
  number  = {3},
  pages   = {410--422},
  year    = {1993},
}

@misc{wang2005pcbpanel,
  author       = {Wang, Jim and Potter, Scott},
  title        = {Method for {Printed Circuit Board} Panelization},
  howpublished = {U.S. Patent Application US20050086616A1},
  year         = {2005},
  month        = apr,
  note         = {Published April 21, 2005; Application No. 10/686,054}
}

@article{xu2026improved,
  author  = {Xu, Huijie and Luo, Qifang and Zhou, Yongquan},
  title   = {An Improved Differential Evolution Algorithm Combined with Vector {NFP} and Mixed-Integer Programming for Solving {2D} Irregular Layout Problem},
  journal = {Expert Systems with Applications},
  volume  = {298},
  pages   = {129621},
  year    = {2026},
}

@article{pantoja2024normalized,
  author  = {Pantoja-Benavides, Germ{\'a}n and {\'A}lvarez-Mart{\'i}nez, David and Parre{\~n}o Torres, Francisco},
  title   = {The Normalized Direct Trigonometry Model for the Two-Dimensional Irregular Strip Packing Problem},
  journal = {Mathematics},
  volume  = {12},
  number  = {15},
  pages   = {2414},
  year    = {2024},
}

@article{lou2025efficient,
  author  = {Lou, Liyuan and Li, Wanyun and Yu, Jingle and Wang, Xin and Zhan, Zongqian},
  title   = {An Efficient Irregular Texture Nesting Method via Hybrid {NFP-SADE} with Adaptive Container Resizing},
  journal = {Photogrammetric Engineering \& Remote Sensing},
  volume  = {91},
  number  = {11},
  pages   = {681--691},
  year    = {2025},
}

@article{fang2012solving,
  author  = {Fang, Yao and Luo, Jiaxiang and Hu, Yueming},
  title   = {Solving Two-Dimensional Rectangular Boards Packing and Stacking Problems with Discrete Differential Evolution Algorithm},
  journal = {Journal of Computer-Aided Design \& Computer Graphics},
  volume  = {24},
  number  = {3},
  pages   = {406--413},
  year    = {2012}
}

@article{gomez2018evolutionary,
  author  = {Gomez, Juan Carlos and Terashima-Mar{\'i}n, Hugo},
  title   = {Evolutionary Hyper-Heuristics for Tackling Bi-Objective {2D} Bin Packing Problems},
  journal = {Genetic Programming and Evolvable Machines},
  volume  = {19},
  number  = {1--2},
  pages   = {151--181},
  year    = {2018},
}

@article{wang2025goal,
  author  = {Wang, Sunkanghong and Wang, Runqin and Zhang, Hao and Jing, Fengshi and Liu, Qiang and Wei, Lijun},
  title   = {A Goal-Driven Iterated Local Search Approach Based on the Maximal-Space for the Circle Bin-Packing Problem with Rectangular Items},
  journal = {Computers \& Operations Research},
  volume  = {186},
  pages   = {107301},
  year    = {2026},
}

@article{parreno2010hybrid,
  author  = {Parre{\~n}o, Francisco and Alvarez-Vald{\'e}s, Ram{\'o}n and Oliveira, Jos{\'e} Fernando and Tamarit, Jos{\'e} Manuel},
  title   = {A Hybrid {GRASP/VND} Algorithm for Two- and Three-Dimensional Bin Packing},
  journal = {Annals of Operations Research},
  volume  = {179},
  number  = {1},
  pages   = {203--220},
  year    = {2010},
}

@article{zhu2012new,
  author  = {Zhu, Wenbin and Lim, Andrew},
  title   = {A New Iterative-Doubling {Greedy--Lookahead} Algorithm for the Single Container Loading Problem},
  journal = {European Journal of Operational Research},
  volume  = {222},
  number  = {3},
  pages   = {408--417},
  year    = {2012},
}

@article{gonccalves2020mip,
  author  = {Gon{\c{c}}alves, Jos{\'e} Fernando and W{\"a}scher, Gerhard},
  title   = {A {MIP} Model and a Biased Random-Key Genetic Algorithm Based Approach for a Two-Dimensional Cutting Problem with Defects},
  journal = {European Journal of Operational Research},
  volume  = {286},
  number  = {3},
  pages   = {867--882},
  year    = {2020},
}

@article{cherri2016robust,
  author  = {Cherri, Luiz H. and Mundim, Leandro R. and Andretta, Marina and Toledo, Franklina M. B. and Oliveira, Jos{\'e} F. and Carravilla, Maria Ant{\'o}nia},
  title   = {Robust Mixed-Integer Linear Programming Models for the Irregular Strip Packing Problem},
  journal = {European Journal of Operational Research},
  volume  = {253},
  number  = {3},
  pages   = {570--583},
  year    = {2016},
}

@article{glover1989tabu,
  author  = {Glover, Fred},
  title   = {{Tabu Search---Part I}},
  journal = {ORSA Journal on Computing},
  volume  = {1},
  number  = {3},
  pages   = {190--206},
  year    = {1989},
}

@article{meng2025enhancing,
  title={Enhancing two dimensional irregular pattern packing using a modified genetic algorithm and image processing},
  author={Meng, Longhui and Ding, Liang and Atli, Maen and Khan, Aqib Mashood and Shan, Yicai and Farooq, Muhammad Umar},
  journal={Engineering Applications of Artificial Intelligence},
  volume={155},
  pages={111040},
  year={2025},
  publisher={Elsevier},
}

@article{luo2026permutation,
  title={A permutation-coded evolutionary algorithm for optimizing the irregular bin packing layout in industrial manufacturing},
  author={Luo, Qiang and Tang, Zuogan and Pan, Chunrong},
  journal={Engineering Applications of Artificial Intelligence},
  volume={173},
  pages={114452},
  year={2026},
  publisher={Elsevier},
}

@article{liu2026modular,
  title={A modular adaptive hybrid metaheuristic based on distributed population evolution for {2D} irregular packing problems},
  author={Liu, Shuo and Zhao, Fu and Gong, Yanjue},
  journal={Mathematics},
  volume={14},
  number={8},
  pages={1301},
  year={2026},
  publisher={MDPI},
}

@article{zhang2009jade,
  title={JADE: Adaptive differential evolution with optional external archive},
  author={Zhang, Jingqiao and Sanderson, Arthur C.},
  journal={IEEE Transactions on Evolutionary Computation},
  volume={13},
  number={5},
  pages={945--958},
  year={2009},
}

@article{cheng2024fitness,
  title={Adaptive differential evolution with fitness-based crossover rate for global numerical optimization},
  author={Cheng, Lianzheng and Zhou, Jia-Xi and Hu, Xing and Mohamed, Ali Wagdy and Liu, Yun},
  journal={Complex \& Intelligent Systems},
  volume={10},
  pages={551--576},
  year={2024},
}

@article{burke2006bottom,
  title={A New Bottom-Left-Fill Heuristic Algorithm for the Two-Dimensional Irregular Packing Problem},
  author={Burke, Edmund and Hellier, Robert and Kendall, Graham and Whitwell, Glenn},
  journal={Operations Research},
  volume={54},
  number={3},
  pages={587--601},
  year={2006},
}

@article{chehrazad2022fast,
  title={A Fast and Scalable Bottom-Left-Fill Algorithm to Solve Nesting Problems Using a Semi-Discrete Representation},
  author={Chehrazad, Sahar and Roose, Dirk and Wauters, Tony},
  journal={European Journal of Operational Research},
  volume={300},
  number={3},
  pages={809--826},
  year={2022},
}





%
\end{document}